\documentclass[11pt,a4paper]{article}
\usepackage[T1]{fontenc}
\usepackage{lmodern,amsmath,amssymb,amsthm,mathtools,mathrsfs}
\usepackage[margin=27mm]{geometry}
\usepackage{microtype,enumitem,xcolor}
\usepackage[colorlinks=true,linkcolor=blue!40!black,citecolor=blue!40!black,urlcolor=blue!40!black]{hyperref}
\hypersetup{
  pdftitle={Stationary Homogenization of Global Subsolution Actions for Measurable Hamiltonians},
  pdfauthor={Qianyun Miao, Yuan Zhou and Hai Zhu},
  bookmarksnumbered=true,
  bookmarksopen=true
}
\newcommand{\authoremail}[1]{%
  \textit{Email~address}\enspace\href{mailto:#1}{\textcolor{black}{\texttt{#1}}}}
\numberwithin{equation}{section}
\newtheorem{theorem}{Theorem}[section]
\newtheorem{proposition}[theorem]{Proposition}
\newtheorem{lemma}[theorem]{Lemma}
\newtheorem{corollary}[theorem]{Corollary}
\theoremstyle{definition}
\newtheorem{definition}[theorem]{Definition}

\newtheorem{remark}[theorem]{Remark}
\newcommand{\R}{\mathbb R}
\newcommand{\N}{\mathbb N}
\newcommand{\Q}{\mathbb Q}
\newcommand{\Z}{\mathbb Z}

\newcommand{\eps}{\varepsilon}
\newcommand{\HH}{\overline H}

\newcommand{\crit}{c(H)}
\newcommand{\Lip}{\operatorname{Lip}}
\newcommand{\esssup}{\mathop{\operatorname{ess\,sup}}}

\newcommand{\Slam}{\mathcal S_\lambda}
\newcommand{\dist}{\operatorname{dist}}
\setlist[enumerate]{itemsep=3pt}
\newcommand{\proofstep}[2]{%
  \par\smallskip\noindent\textit{Step~#1. #2}%
  \par\nobreak}
\begin{document}
\title{Stationary Homogenization of Global Subsolution Actions\\for Measurable Hamiltonians}
\author{%
  Qianyun Miao\thanks{School of Mathematics and Statistics,
    Beijing Institute of Technology, Beijing 100081, P.~R.~China.\newline
    \authoremail{qianyunm@bit.edu.cn}}%
  \and
  Yuan Zhou\thanks{School of Mathematical Sciences,
    Beijing Normal University, No.~19 Xinjiekou Waidajie,
    Haidian District, Beijing 100875, P.~R.~China.
    \authoremail{yuan.zhou@bnu.edu.cn}}%
  \and
  Hai Zhu\thanks{Corresponding author. School of Mathematical Sciences,
    University of Chinese Academy of Sciences, Beijing 100049, P.~R.~China.
    \authoremail{zhuhai25@mails.ucas.ac.cn}}%
}
\date{}
\begingroup
  \makeatletter
  \renewcommand*{\@fnsymbol}[1]{%
    \ifcase#1\or\textdagger\or\textdaggerdbl\or\textasteriskcentered\else\@ctrerr\fi}
  \makeatother
  \maketitle
\endgroup
\begin{abstract}
For a stationary ergodic Hamiltonian $H$, let $S_\lambda(x,y,\omega)$ be the
largest increment from $x$ to $y$ of a global Lipschitz function satisfying
$H(\cdot,Dw,\omega)\le\lambda$ almost everywhere. We assume measurability in space, lower semicontinuity and level convexity
in momentum, uniform coercivity and uniform upper bounds on bounded
momentum sets. We prove that, on a
single event of probability one, at every admissible level $\lambda$,
\[
 \eps S_\lambda(x/\eps,y/\eps,\omega)
 \xrightarrow{\ \eps\downarrow0\ }\max_{\overline H(p)\le\lambda}p\cdot(y-x)
 \quad\text{locally uniformly in }(x,y).
\]
Here $\overline H$ is the effective Hamiltonian of $H$
with stationary increments of mean zero. Every cell infimum is attained,
and the least admissible level is $\min\overline H$.

\end{abstract}
\begingroup
  \pdfbookmark[1]{Contents}{contents}
  \hypersetup{linkcolor=blue!86!black,linktoc=all}
  \makeatletter
  \let\savedsectionline\l@section
  \let\savedsubsectionline\l@subsection
  \renewcommand{\l@section}[2]{%
    \savedsectionline{#1}{{\hypersetup{linkcolor=black}#2}}}
  \renewcommand{\l@subsection}[2]{%
    \savedsubsectionline{#1}{{\hypersetup{linkcolor=black}#2}}}
  \makeatother
  \tableofcontents
\endgroup
\clearpage
\section{Introduction and main result}
\label{rand:introduction}

Let $H(x,p,\omega)$ be a stationary ergodic Hamiltonian on
$\R^n\times\R^n$. For a realization $\omega$ and a number $\lambda\in\R$,
consider the class
\begin{equation}\label{rand:global-class}
 \Slam(\omega)=
 \{w\in\Lip(\R^n): H(x,Dw(x),\omega)\le\lambda
                         \text{ for a.e. }x\in\R^n\}.
\end{equation}
Here $\Lip(\R^n)$ denotes the globally Lipschitz functions, which may be
unbounded. We call $\lambda$ admissible if $\Slam(\omega)\ne\varnothing$
and define the action from $x$ to $y$ by
\begin{equation}\label{rand:action-definition}
 S_\lambda(x,y,\omega)=
 \sup_{w\in\Slam(\omega)}\{w(y)-w(x)\}.
\end{equation}
We are interested in the limit of $\eps S_\lambda(x/\eps,y/\eps,\omega)$
as $\eps$ tends to zero, in particular at the least admissible level.

Even for an autonomous Hamiltonian the order of the endpoints matters.
For example, if $H(p)=|p-b|$ with $b\in\R^n$, then $w-b\cdot x$ is
$\lambda$-Lipschitz for every admissible $w$. Testing with affine
functions gives
\[
 S_\lambda(x,y)=b\cdot(y-x)+\lambda|y-x|,\qquad \lambda\ge0.
\]
Thus the action may take negative values. At $\lambda=0$ the only
admissible gradient is $b$, and the action vanishes in every direction
orthogonal to $b$.

For continuous convex Hamiltonians, Davini and Siconolfi~\cite{DS2011}
identified the large-scale limit of the intrinsic semidistance with
the support function of an effective sublevel, down to the free critical
value. We ask whether this identification persists for measurable
coefficients when the momentum sublevels are merely closed and convex.
The formulation \eqref{rand:global-class} is insensitive to changes of
$H(x,\cdot,\omega)$ on a spatial null set. The difficulty is to recover
the slopes supporting the limit by subsolutions at the prescribed
level.

We present the precise assumptions and main conclusions in
\ref{sec:results}. The main strategy of the proof is discussed in
\ref{sec:ideas}, while \ref{sec:background} provides a review
of previous work and relevant background.

\subsection{The stationary cell problem and main result}
\label{sec:results}
Let $n\ge1$ and $(\Omega,\mathcal B,\mathbb P)$ be a
standard Borel probability space. Let $(\tau_x)_{x\in\R^n}$ be a jointly
Borel, measure-preserving action of $\R^n$ on $\Omega$. We assume that every measurable function that is invariant almost surely under each \(\tau_x\) is almost surely constant. This is precisely the ergodicity of the action \(\{\tau_x\}\). Equivalently,
\[
f\circ\tau_x=f \quad \text{a.s. for every }x
\qquad\Longrightarrow\qquad
f \text{ is a.s. constant}.
\]
 Given a jointly Borel function
$\mathsf H:\Omega\times\R^n\to\R$, set
\[
\mathsf H(\tau_x\omega,p).
\]

The following assumptions hold on a common Borel set
$\Omega_0\subset\Omega$ of probability one.
\begin{enumerate}[label=(A\arabic*),ref=A\arabic*]
\item For every $\omega\in\Omega_0$, $\mathsf H(\omega,\cdot)$ is
finite, lower semicontinuous and level convex. Thus, for $p,q\in\R^n$
and $0\le t\le1$,
\[
 \mathsf H(\omega,tp+(1-t)q)
 \le\max\{\mathsf H(\omega,p),\mathsf H(\omega,q)\}.
\]
\item For $R\ge0$ there is a finite deterministic constant $M_R>1$
such that $\mathsf H(\omega,p)\le M_R$ whenever $\omega\in\Omega_0$
and $|p|\le R$.
\item For $\lambda\in\R$ there is a finite deterministic constant
$R_\lambda\ge1$ such that, for all $\omega\in\Omega_0$,
\[
 \mathsf H(\omega,p)\le\lambda\quad\Longrightarrow\quad |p|\le R_\lambda .
\]
\end{enumerate}
For convenience, in what follows we write
\begin{equation}\label{rand:stationary-H}
	H(x,p,\omega)=\mathsf H(\tau_x\omega,p), 
\end{equation} and we take $M_R$ and $R_\lambda$ nondecreasing in their respective
parameters.

To describe a macroscopic slope \(p\), we seek a subsolution of the form
\(p\cdot x+\varphi(x,\omega)\) whose second term has zero mean increment.
To this end, we introduce Definition~\ref{rand:corrector-class}.

\begin{definition}
	\label{rand:corrector-class}
	Let $\mathcal C$ denote the class of jointly Borel measurable functions $\varphi:\R^n\times\Omega\to\R$ satisfying:
	\begin{enumerate}[label=(\roman*)]
		\item $\varphi(0,\omega)=0$ for $\mathbb P$-almost every $\omega\in\Omega$;
		\item there exists a finite deterministic constant $L_\varphi\ge0$ such that $x\mapsto\varphi(x,\omega)$ is globally $L_\varphi$-Lipschitz on $\R^n$ for $\mathbb P$-almost every $\omega\in\Omega$;
		\item for each fixed shift $h\in\R^n$, there is a full-probability set $\Omega_{\varphi,h}\in\mathcal B$ such that for all $\omega\in\Omega_{\varphi,h}$,
		\begin{equation}\label{rand:stationary-increments}
			\varphi(x+h,\omega)-\varphi(h,\omega)=\varphi(x,\tau_h\omega)\qquad\text{for all }x\in\R^n;
		\end{equation}
		\item $\mathbb E[\varphi(x,\cdot)]=0$ for every $x\in\R^n$.
	\end{enumerate}
\end{definition}

\begin{definition}\label{rand:effective-cell}
The effective Hamiltonian and its minimum level 
are defined by
\begin{align}
 \HH(p)&=\inf_{\varphi\in\mathcal C}
 \operatorname*{ess\,sup}_{(x,\omega)\in \R^n\times\Omega}
 H(x,p+D_x\varphi(x,\omega),\omega), \label{rand:cell-definition}\\
 \crit&=\inf_{p\in\R^n}\HH(p).
\end{align}
\end{definition}
\begin{theorem}\label{rand:main}
	Assume \textup{(A1)--(A3)}. The function $\HH$ is finite, lower
	semicontinuous, level convex and coercive. The infimum in
	\eqref{rand:cell-definition} is attained for each $p\in\R^n$, and
	$\crit$ is a finite attained minimum.
\end{theorem}

Next, we write sublevel sets of (\ref{rand:cell-definition}) by 
\begin{equation}
 \mathcal K_\lambda=\{p\in\R^n:\HH(p)\le\lambda\}.
\label{rand:effective-sublevels}
\end{equation}
For $\mathcal K_\lambda\ne\varnothing$ we write its support function as
\begin{equation}\label{rand:support-definition}
 \HH_\lambda^*(z)=\max_{p\in \mathcal K_\lambda}p\cdot z .
\end{equation}

\begin{remark}\label{rem:K-lambda-nonempty}
	The set \(\mathcal K_\lambda\) is nonempty when \(\lambda>c(H)\) and empty when \(\lambda<c(H)\). The critical case \(\lambda=c(H)\) is not determined here. Throughout, we only consider \(\mathcal K_\lambda\) when it is nonempty.
\end{remark}

\begin{theorem}\label{rand:main2}
Assume \textup{(A1)--(A3)}. There exists an invariant Borel set $\Omega_*$ of probability one
such that for every $\omega\in\Omega_*$ the following hold.
\begin{enumerate}[label=\textup{(\roman*)}]
\item For every $\lambda\in\R$, $\Slam(\omega)\ne\varnothing$ if and
only if $\lambda\ge\crit$.
\item For every $\lambda\ge\crit$ and every compact
$K\subset\R^n\times\R^n$,
\begin{equation}\label{rand:main-limit}
 \lim_{\eps\downarrow0}\sup_{(x,y)\in K}
 \left|\eps S_\lambda(x/\eps,y/\eps,\omega)
                         -\HH_\lambda^*(y-x)\right|=0 .
\end{equation}
\end{enumerate}

In particular, for each $p\in \mathcal K_\lambda$ we can choose
$\varphi_p\in\mathcal C$ such that almost surely
\[
 H(x,p+D_x\varphi_p(x,\omega),\omega)\le\lambda
 \quad\text{for a.e. }x\in\R^n .
\]
\end{theorem}

We make no claim of uniform convergence in $\lambda$.
There is, however, a useful uniformity with respect to translations.

\begin{remark}\label{rand:rescaling}
For $H^{\eps,\theta}(x,p,\omega)=H(x/\eps+\theta,p,\omega)$,
$\theta\in\R^n$, the corresponding action satisfies
\begin{equation}\label{rand:scaling}
 S_\lambda^{\eps,\theta}(x,y,\omega)
 =\eps S_\lambda(x/\eps+\theta,y/\eps+\theta,\omega).
\end{equation}
Indeed, $w\mapsto\eps w(\cdot/\eps+\theta)$ is a bijection between
the two admissible classes with inverse
$v\mapsto\eps^{-1}v(\eps(\cdot-\theta))$. It multiplies increments by
$\eps$ at the corresponding endpoints.
\end{remark}

\begin{corollary}\label{rand:bounded-shifts}
For $\omega\in\Omega_*$, $\lambda\ge\crit$, $0\le B<\infty$ and
$K\subset\R^n\times\R^n$ compact,
\begin{equation}\label{rand:bounded-shift-limit}
 \lim_{\eps\downarrow0}
 \sup_{|\eps\theta|\le B}\sup_{(x,y)\in K}
 \left|S_\lambda^{\eps,\theta}(x,y,\omega)
                  -\HH_\lambda^*(y-x)\right|=0 .
\end{equation}
\end{corollary}
\begin{proof}
Apply \eqref{rand:main-limit} on the compact set
$\{(x+a,y+a):(x,y)\in K,\ |a|\le B\}$ and take $a=\eps\theta$ in
\eqref{rand:scaling}. The difference of the endpoints is unchanged.
\end{proof}
\begin{remark}
The bound on $\eps\theta$ matters. For instance, in dimension one take
$H(x,p,\omega)=a(x,\omega)p^2$, where $a$ takes independent values
$1$ and $4$ with equal probabilities on successive unit intervals,
with an independent uniform shift of the grid. At level one the action
from left to right is the integral of $a^{-1/2}$. Its rescaled value
on $[0,1]$ tends almost surely to $3/4$ at phase zero. Almost surely
there are arbitrarily long runs of cells with $a=1$, so a translation
chosen after observing the environment can make this value equal to
$1$ at every scale.
\end{remark}

\subsection{Main difficulty and idea of the proof}
\label{sec:ideas}

Fix an almost surely admissible level $\lambda$ and a unit vector $e$.
By Theorem~\ref{rand:shape},
\[
 \lim_{t\to\infty}\frac{S_\lambda(0,te,\omega)}{t}=D_\lambda(e)
 \quad\text{almost surely},
\]
where $D_\lambda(e)$ is deterministic. Testing with
$p\cdot x+\varphi_p$ and using the sublinearity of $\varphi_p$ gives
$p\cdot e\le D_\lambda(e)$ for every $p\in\mathcal K_\lambda$.
How can we attain equality without increasing $\lambda$?

A telescoping sum suggests where to place the starting points. Set
\[
 B_y(x,\omega)=S_\lambda(y,x,\omega)-S_\lambda(y,0,\omega),
 \qquad f(t)=\mathbb E S_\lambda(0,te,\cdot).
\]
Each $B_y$ is a subsolution at level $\lambda$. By stationarity,
\[
 \mathbb E B_{-ke}(e,\cdot)=f(k+1)-f(k),\qquad
 \frac1m\sum_{k=0}^{m-1}\mathbb E B_{-ke}(e,\cdot)
 =\frac{f(m)}m\longrightarrow D_\lambda(e).
\]

This gives the desired mean increment. For stationarity, observe that
\[
 B_y(x+h,\omega)-B_y(h,\omega)=B_{y-h}(x,\tau_h\omega).
\]
A transverse shift moves the poles off the ray. We therefore average
over a cylinder $A_T$ of length $T$ along $-e$ and width $2\sqrt T$,
\[
 u_T(x,\omega)=\frac1{|A_T|}\int_{A_T}B_y(x,\omega)\,dy .
\]
The width tends to infinity, so fixed shifts have negligible effect.
It is also $o(T)$, so averaging across the cylinder preserves the limiting mean. Indeed,
\[
 \frac{|(A_T-h)\triangle A_T|}{|A_T|}\longrightarrow0,\qquad
 \mathbb E u_T(e,\cdot)=\frac{f(T)}T+O(T^{-1/2}).
\]
By Lemma~\ref{rand:cocycle-compactness}, suitable convex combinations of the $u_T$
converge to a subsolution $p_e\cdot x+\varphi_e$ with $\varphi_e\in\mathcal C$.
Hence $\HH(p_e)\le\lambda$ and $p_e\cdot e=D_\lambda(e)$.

\begin{remark}\label{rand:coinciding-sublevels}
For a.e. $x$, averaging gradients in the closed convex set
$\{p:H(x,p,\omega)\le\lambda\}$ preserves the constraint.
Even the strict sublevels may coincide at different levels.
For example, \textup{(A1)--(A3)} hold for
\[
 I=[-1,1]\times\{0\}\subset\R^2,\qquad
 H(p)=\dist(p,I)+\mathbf 1_{\{p\notin I\}} .
\]
For $0<a<b\le1$,
\[
 \{H<a\}=\{H<b\}=\{H\le a\}=\{H\le b\}=I .
\]
At either level, a subsolution is independent of $x_2$ and is
$1$-Lipschitz in $x_1$. Testing with $w(x)=\pm x_1$ gives
\[
 S_a(x,y)=S_b(x,y)=|y_1-x_1|.
\]
Raising the level from $a$ to $b$ still leaves no room for a transverse perturbation of the gradient.
\end{remark}

\subsection{Relation to earlier work}
\label{sec:background}

In periodic homogenization, the method of asymptotic expansions
\cite{BLP1978} was followed by the compactness method of Avellaneda
and Lin~\cite{AL1987} and two-scale convergence
\cite{Nguetseng1989,Allaire1992}. For boundary estimates and the
quantitative theory of elliptic systems, see Shen~\cite{ShenBoundary2017,ShenBook2018}.
For higher order elliptic and parabolic systems and for locally periodic
coefficients, see Niu, Shen and Xu~\cite{NSX2018}, Niu and Xu~\cite{NX2018},
and Xu~\cite{Xu2023}.

The stochastic theory goes back to the work of Kozlov~\cite{Kozlov1980}
and Papanicolaou and Varadhan~\cite{PV1981} on elliptic equations.
Dal Maso and Modica~\cite{DalMasoModica1986,DalMasoModica1986Ergodic}
developed the variational theory for random integral functionals.
For subsequent work on unbounded integrands and weaker growth
conditions, see \cite{DG2016,RufSchaeffner2024}. We refer to
\cite{AKM2019} for quantitative stochastic homogenization.

For Hamilton--Jacobi equations, one may fix the energy and study
the cost of joining two points. Camilli and Siconolfi~\cite{CamilliSiconolfi2007}
used an intrinsic distance to solve the periodic cell problem for
measurable eikonal equations. In a stationary ergodic medium,
Armstrong and Souganidis~\cite{AS2012} studied absolute minimizers of
\[
 v\longmapsto \operatorname*{ess\,sup}_{x\in U}
                H(x/\eps,Dv(x),\omega).
\]
Comparison with distance functions allowed them to deduce
homogenization of the minimizers from that of the distances.

For level-set convex Hamilton--Jacobi equations, Armstrong and
Souganidis~\cite{AS2013} considered the maximal subsolution vanishing
at a given point. The triangle inequality for the resulting two-point
function allowed them to apply the subadditive ergodic theorem.
See also Gao~\cite{Gao2015} for comparison at different levels and
Tran and Yu~\cite{TranYu} for rates in the periodic convex case.

Our starting point is the intrinsic semidistance of Davini and
Siconolfi~\cite{DS2011}. They consider continuous stationary ergodic
Hamiltonians, convex in $p$, with uniform superlinear bounds and
minimizing sets of empty interior. Let $c_{\mathrm f}$ be the least
level admitting a global subsolution almost surely, with no prescribed
slope. For $a\ge c_{\mathrm f}$, write
\[
 Z_a(x,\omega)=\{p:H(x,p,\omega)\le a\},\qquad
 \sigma_a(x,q,\omega)=\max_{p\in Z_a(x,\omega)}p\cdot q .
\]
The cost of a Lipschitz curve $\gamma$ and the associated
semidistance are given by
\[
 \ell_a(\gamma,\omega)=
 \int_0^1\sigma_a(\gamma(t),\dot\gamma(t),\omega)\,dt,\qquad
 d_a(x,y,\omega)=\inf_{\substack{\gamma(0)=x\\\gamma(1)=y}}
                  \ell_a(\gamma,\omega).
\]

By \cite[Proposition~4.5]{DS2011}, every subsolution $w$ at
level $a$ satisfies
\[
 w(y)-w(x)\le d_a(x,y,\omega).
\]
Conversely, $d_a(x,\cdot,\omega)$ is itself a subsolution and
vanishes at $x$. Taking it as a test function gives
\[
 d_a(x,y,\omega)=\sup_{w\in\mathcal S_a(\omega)}
                      \{w(y)-w(x)\}=S_a(x,y,\omega).
\]
Davini and Siconolfi~\cite[Theorems~5.1, 5.3 and 6.1]{DS2011}
identify $c_{\mathrm f}$ with the minimum of the effective Hamiltonian
and prove that, for each fixed $a\ge c_{\mathrm f}$, almost surely,
\[
 \eps d_a(x/\eps,y/\eps,\omega)\longrightarrow
 \max_{\HH(p)\le a}p\cdot(y-x)
 \quad\text{locally uniformly in }(x,y).
\]

The separation of sublevels enters when one estimates the lengths
of nearly minimizing curves. For $a>c_{\mathrm f}$, the uniform
local Lipschitz bound in $p$ gives, for some $\delta>0$,
\[
 Z_{c_{\mathrm f}}(x,\omega)+B_\delta(0)\subset Z_a(x,\omega).
\]
Taking support functions and using a critical subsolution $v$ yields
\[
 \ell_a(\gamma,\omega)\ge
 \ell_{c_{\mathrm f}}(\gamma,\omega)+\delta\int_0^1|\dot\gamma(t)|\,dt
 \ge v(y)-v(x)+\delta\,\operatorname{length}(\gamma).
\]
Thus a curve from $0$ to $te$ with cost at most $d_a(0,te,\omega)+1$
has length $O(t)$ as $t\to\infty$. In the proof of
\cite[Theorem~5.3]{DS2011}, a change of parametrization then relates
the cost to the Lagrangian action.
The critical case follows by letting $a\downarrow c_{\mathrm f}$.

For the Hamiltonian in Remark~\ref{rand:coinciding-sublevels},
$\sigma_a(q)=|q_1|$ for $0<a\le1$. One may insert arbitrarily long
vertical excursions into a minimizing curve at no extra cost.
The averaging argument in Section~\ref{sec:ideas} requires no control
on curve lengths.

Related averages of passage-time differences appear in
Gou\'er\'e~\cite{Gouere2007} and Damron and Hanson~\cite{DH2014}.
Cardaliaguet and Souganidis~\cite{CS2017} use conditional expectations
to construct a subcorrector on the original probability space.

For deterministic measurable Hamiltonians, a second difficulty
concerns the values of the coefficients along a curve. A curve may
lie entirely in a spatial null set. Camilli and Siconolfi~\cite{CamilliSiconolfi2007}
address this issue through transversality to null sets.

Koskela, Shanmugalingam and Zhou~\cite{KSZ2014} studied the intrinsic
distance of a measurable elliptic quadratic form. For a symmetric, uniformly
elliptic matrix field $A$ on $\R^n$, their distance takes the form
\[
 d_A(x,y)=\sup\bigl\{w(y)-w(x): w\in\Lip(\R^n),\
              Dw\cdot A Dw\le1\ \text{a.e.}\bigr\}.
\]
This is precisely $S_1$ for $H(x,p)=p\cdot A(x)p$.

For more general measurable Hamiltonians, Liu and Zhou
\cite[Theorem~1.3]{LiuZhou2023} obtained an equivalence between the
gradient constraint and a bound on increments. In the Euclidean case,
under their hypotheses, which include $H(x,0)=\min_p H(x,p)=0$,
the result reads
\[
 H(x,Dw(x))\le\lambda\ \text{a.e. in }U
 \quad\Longleftrightarrow\quad
 w(y)-w(x)\le d_\lambda^U(x,y)\quad(x,y\in U).
\]
Here $U\subset\R^n$ is a bounded domain, $n\ge2$, $w\in W^{1,\infty}(U)\cap C(U)$,
$\lambda\ge0$, and $d_\lambda^U$ is their intrinsic distance.

For the global action, the same characterization holds even when
constants are inadmissible. Fix $\omega\in\Omega_*$ and $\lambda\ge\crit$.
If $w:\R^n\to\R$ satisfies $w(y)-w(x)\le S_\lambda(x,y,\omega)$ for
all $x,y$, then $S_\lambda(y,y,\omega)=0$ gives
\[
 w(y)=\inf_{x\in\R^n}\{w(x)+S_\lambda(x,y,\omega)\}.
\]
Each function in the infimum is a subsolution by
Proposition~\ref{rand:envelope}. Hence $w\in\Slam(\omega)$ by
Proposition~\ref{rand:subsolution-closure}\textup{(iv)}. The converse
follows from \eqref{rand:action-definition}.

\section{Closed constraints and the stationary cell problem}
\label{rand:foundations}

In this section, the first step is compactness for closed
convex gradient constraints. We record the algebraic and envelope
closure properties of the global subsolution class separately in
Proposition~\ref{rand:subsolution-closure}. We then replace periodic
correctors by correctors with stationary increments. These analytic
closure arguments are carried out in each fixed regular environment.

Let $\Omega_0$ be the full-probability Borel set in \textup{(A1)--(A3)}, and define
\[
 \Omega_{\mathrm{reg}}=\left\{\omega\in\Omega:\int_{B_m}\mathbf1_{\Omega\setminus\Omega_0}(\tau_x\omega)\,dx=0\text{ for every }m\in\N\right\},
\]
where $B_m=\{x\in\R^n:|x|<m\}$. By Tonelli's theorem and probability preservation, 
\[\mathbb E[\int_{B_m}\mathbf1_{\Omega\setminus\Omega_0}(\tau_x\omega)\,dx]=\int_{B_m}\mathbb P(\Omega\setminus\Omega_0)\,dx=0,\]
 so $\Omega_{\mathrm{reg}}\in\mathcal B$ and $\mathbb P(\Omega_{\mathrm{reg}})=1$. 
 
 For any $\omega\in\Omega_{\mathrm{reg}}$, the exceptional spatial set \[N_\omega=\{x\in\R^n:\tau_x\omega\notin\Omega_0\}\] has Lebesgue measure zero. Because $N_{\tau_z\omega}=N_\omega-z$ has the same Lebesgue measure, $\tau_z(\Omega_{\mathrm{reg}})=\Omega_{\mathrm{reg}}$ for every $z\in\R^n$. 
 
 Thus, for every $\omega\in\Omega_{\mathrm{reg}}$ and every $x\in\R^n\setminus N_\omega$, $p\mapsto H(x,p,\omega)$ satisfies \textup{(A1)--(A3)} simultaneously for all $p\in\R^n$.

\begin{lemma}
\label{rand:closed-constraints}
Fix $\omega\in\Omega_{\mathrm{reg}}$, and let
$D\subset\mathbb R^n$ be a nonempty open set.
Suppose that
\[
w_j\in W_{\mathrm{loc}}^{1,\infty}(D)\cap C(D),
\qquad
w_j\longrightarrow w
\quad\text{locally uniformly in }D,
\]
and for every compact set $K\Subset D$, $
\sup\limits_{j\ge1}\|Dw_j\|_{L^\infty(K)}<\infty.$
Let $\lambda_j\to\lambda\in\mathbb R$, and assume that for every $j$,
\[
H(x,Dw_j(x),\omega)\le\lambda_j
\qquad\text{for almost every }x\in D.
\]
Then $
w\in W_{\mathrm{loc}}^{1,\infty}(D)\cap C(D),$
and
\[
H(x,Dw(x),\omega)\le\lambda
\qquad\text{for almost every }x\in D.
\]
\end{lemma}
\begin{proof}We use Mazur Theorem to get the pointwise convergence and obtain the lemma by the closed convexity of sublevel sets.

First, we prove $Dw_j \rightharpoonup Dw$ in $L^2(B;\mathbb R^n)$. fix an open ball $B$ such that $\overline{B}\subset D$. Since  $\|Dw_j\|_{L^\infty(B)}\leq M_B$ for all $j$ and $w_j$ converges uniformly to $w$ on $\overline{B}$. Therefore, weak Sobolev compactness implies that $w\in W^{1,\infty}(B)$ and $\|Dw\|_{L^\infty(B)}\leq M_B$ . By integration by parts, we can further obtain that $Dw_j \rightharpoonup Dw$ in $L^2(B;\mathbb R^n)$.

Second, we get $Dw_j$ in a closed convex set. $\forall \delta >0$, due to $\lambda_j \to \lambda$ as $j\to\infty$, there exists an integer $J_\delta$ such that $\lambda_j \le \lambda + \delta$, when $j \ge J_\delta$. So we have 
\[H(x,Dw_j(x),\omega) \le \lambda_j \le \lambda + \delta
\quad\text{for a.e. } x \in D,\quad j \ge J_\delta.\]

Set
\[
 K_{x,\lambda+\delta}
 :=\{q\in\R^n:H(x,q,\omega)\le\lambda+\delta\}.
\]
We have $Dw_j(x) \in K_{x,\lambda+\delta}$ for a.e. $x\in D$ when $j \ge J_\delta$. The lower semicontinuity of $H(x,\cdot,\omega)$ implies that the sublevel set $K_{x,\lambda+\delta}$ is closed and the definition of level‑convexity means that every sublevel set of $H(x,\cdot,\omega)$ is convex. Consequently, $K_{x,\lambda+\delta}$ is a closed convex subset of $\mathbb R^n$. 

Next, for each $J\ge J_\delta$, we consider terms starting from $J+1$.
By Mazur's theorem there are finite convex combinations
\[
 Z_J=\sum_{j=J+1}^{N_J}\alpha_{j,J}Dw_j,\qquad
 \alpha_{j,J}\ge0,\qquad
 \sum_{j=J+1}^{N_J}\alpha_{j,J}=1,
\]
such that $Z_J$ converges strongly in $L^2(B;\R^n)$ to $Dw$ as $J \to \infty$. Since $K_{x,\lambda+\delta}$ is closed convex,
we get $H(x,Z_J,\omega)\le\lambda+\delta$ almost everywhere in $B$. Passing to a subsequence and relabeling, we have 
\[
\|Z_J-Dw\|_{L^2(B)}^2\le2^{-J}.
\]
\[
\implies \int_B\sum\limits_{J=1}^\infty|Z_J(x)-Dw(x)|^2\,dx=\sum\limits_{J=1}^\infty\|Z_J-Dw\|_{L^2(B)}^2\le\sum\limits_{J=1}^\infty2^{-J}<\infty,
\]
where we use the monotone convergence theorem, so
\[\sum\limits_{J=1}^\infty|Z_J(x)-Dw(x)|^2<\infty
\implies Z_J\to Dw \quad a.e\text{ } x\in B.
\]

Finally, since $K_{x,\lambda+\delta}$ is closed, we obtain $Dw(x)\in K_{x,\lambda+\delta}$ for a.e. $x\in B$. Taking $\delta=1/m$, $m\ge1$, and a countable
cover of $D$ by balls compactly contained in $D$ proves both
$w\in W^{1,\infty}_{\mathrm{loc}}(D)$ and $H(x,Dw,\omega)\le\lambda \quad a.e\text{ } x\in D$.
\end{proof}

\begin{proposition}
\label{rand:subsolution-closure}
Fix $\omega\in\Omega_{\mathrm{reg}}$ and $\lambda\in\R$. 
The class $\mathcal S_\lambda(\omega)$ has the following closure
properties:
\begin{enumerate}[label=\textup{(\roman*)}]
\item If $w\in\mathcal S_\lambda(\omega)$ and $t\in\R$, then
      $w+t\in\mathcal S_\lambda(\omega)$.
\item If $w_1,\ldots,w_N\in\mathcal S_\lambda(\omega)$, then
      $\max\limits_{1\le i\le N}w_i$ and $\min\limits_{1\le i\le N}w_i$
      belong to $\mathcal S_\lambda(\omega)$.
\item If $w_1,\ldots,w_N\in\mathcal S_\lambda(\omega)$ and
      $\alpha_i\ge0$ with $\sum\limits_{i=1}^N\alpha_i=1$, then
      $\sum\limits_{i=1}^N\alpha_iw_i\in\mathcal S_\lambda(\omega)$.
\item Let $\{w_\gamma:\gamma\in I\}$ be a nonempty family in
      $\mathcal S_\lambda(\omega)$, with an arbitrary index set $I$.
      If the pointwise envelope
      \[
       w^+(x):=\sup_{\gamma\in I}w_\gamma(x)
      \]
      is finite for every $x\in\R^n$, then
      $w^+\in\mathcal S_\lambda(\omega)$. The same conclusion
      holds for $w^-(x):=\inf\limits_{\gamma\in I}w_\gamma(x)$ whenever
      that envelope is finite for every $x$.
\end{enumerate}
Moreover, every
$w\in\mathcal S_\lambda(\omega)$ is globally $R_\lambda$-Lipschitz, where the constant \(R_\lambda\) is given in assumption (A3).
\end{proposition}
\begin{proof}
Fix $\omega$ and $\lambda$ as in the statement. By (A3), 
$|Dw|\le R_\lambda$ almost everywhere for every
$w\in\mathcal S_\lambda(\omega)$. Using mollification integrals, we obtain the bound for $w$ through local uniform convergence of mollifications. This gives the global estimate
\[
 |w(x)-w(y)|\le R_\lambda|x-y|
 \qquad(x,y\in\R^n).
\]
Constant shifts do not alter the gradient, proving \textup{(i)}.

To prove \textup{(ii)}, it suffices to consider two functions.
Write
\[
 \max\{w_1,w_2\}=w_2+(w_1-w_2)_+.
\]
Since $D(w_1-w_2)=0$ a.e. on $\{w_1=w_2\}$,
\[
D\max\{w_1,w_2\}
=\mathbf 1_{\{w_1>w_2\}}Dw_1+\mathbf 1_{\{w_1\le w_2\}}Dw_2
\quad\text{a.e.}
\]
It follows that $H(x,D\max\{w_1,w_2\},\omega)\le \lambda$ a.e. The same proof for $\min\{w_1,w_2\}$.

For \textup{(iii)}, level convexity gives
\[
 H\left(x,D\left(\sum_{i=1}^N\alpha_iw_i\right)(x),\omega\right)
 =
 H\left(x,\sum_{i=1}^N\alpha_iDw_i(x),\omega\right)
 \le\max_{1\le i\le N}H(x,Dw_i(x),\omega)
 \le\lambda.
\]
So it belongs to the required class.

We prove \textup{(iv)} first for the upper envelope. 
Choose a countable dense set $\{x_m:m\ge1\}$ in $\R^n$.
For each pair $m,k\ge1$, the definition of the supremum supplies
a function $w_{m,k}$ from the family such that
\[
 w^+(x_m)-\frac1k<w_{m,k}(x_m)\le w^+(x_m).
\]
Set
\[
 W_j^+:=\max_{1\le m,k\le j}w_{m,k}.
\]
By \textup{(ii)}, $W_j^+\in\mathcal S_\lambda(\omega)$, and
$W_j^+\le w^+$ everywhere. For $j\ge m$,
\[
 0\le w^+(x_m)-W_j^+(x_m)<\frac1j.
\]
Thus $W_j^+\to w^+$ at every point of the dense set. Finally, we prove that \(W_j^+\) converges locally uniformly to \(w^+\), and Lemma~\ref{rand:closed-constraints} shows that $w^+$ in $\mathcal S_\lambda(\omega)$.

For every compact subset \(K\subset\mathbb R^n\), the sequence \(\{x_m\}_{m=1}^\infty\) is dense in \(\mathbb R^n\). Thus for any \(r>0\), the family \(\{B(x_m,r)\}_{m=1}^\infty\) covers $K$, and hence there exists a finite subcover \(\{B(x_m,r)\}_{m=1}^N\) of $K$. Consequently, for all \(x\in K\), there exists some \(x_i\) with \(i\in\{1,2,\dots,N\}\) such that \(|x-x_i|\le r\). For $j\ge N$,
\[
\begin{split}
\implies |W_j^+(x) - w^+(x)|
&\le |W_j^+(x) - W_j^+(x_i)|+|W_j^+(x_i) - w^+(x_i)|+|w^+(x_i) - w^+(x)| \\
&\le R_\lambda |x-x_i|+\frac1j+R_\lambda |x-x_i|
\le 2R_\lambda r+ \frac1j
\end{split}
\]
\[
 \implies \sup_{x\in K}|W_j^+(x)-w^+(x)|
 \le
 \frac{1}{j}+2R_\lambda r.
\]
Let $j\to\infty$ and $r\downarrow0$, we finish our proof.

The case for the lower envelope follows by the same argument.
\end{proof}

\subsection{Stationary increments and the cell formula}
\label{rand:cells}

The random replacement for a periodic corrector is a normalized
Lipschitz function with stationary increments and zero mean increments.
Its values need not form a stationary random field. We record the
compactness and sublinearity facts needed to make the cell formula
precise. All expectations below are finite because normalization and
a deterministic Lipschitz bound imply $|u(x,\omega)|\le L|x|$.

\begin{lemma}
\label{lem:random-convex-compactness}
\label{rand:cocycle-compactness}
Fix $\lambda\in\mathbb R$. Let $u_j:\mathbb R^n\times\Omega\to\mathbb R$ be jointly
measurable functions such that, almost surely,
\begin{equation}
\label{0.000}
u_j(0,\omega)=0,
\qquad
\operatorname{Lip}(u_j(\cdot,\omega))\le L
\end{equation}
for a common deterministic constant $L<\infty$, and
\[
H(x,Du_j(x,\omega),\omega)\le\lambda
\quad\text{a.e.}x\in\mathbb R^n.
\]
Suppose that, for every fixed $h\in\mathbb R^n$ and $r>0$,
\begin{equation}
\label{eq:approximate-cocycle-defect}
\operatorname*{ess\,sup}_{\omega\in\Omega}
\sup_{|x|\le r}
\left|
u_j(x+h,\omega)-u_j(h,\omega)
-u_j(x,\tau_h\omega)
\right|
\longrightarrow0
\qquad(j\to\infty).
\end{equation}

Then there exist a subsequence $(u_{j_\ell})$ and finite
convex combinations
\[
v_k=\sum_{\ell=k}^{N_k}\alpha_{k,\ell}u_{j_\ell},
\qquad
\alpha_{k,\ell}\ge0,
\qquad
\sum_{\ell=k}^{N_k}\alpha_{k,\ell}=1,
\]
with indices and coefficients independent of $\omega$,
such that $v_k$ converges almost surely locally uniformly
in $\mathbb R^n$ to a jointly measurable function $u$.
Almost surely,
\[
u(0,\omega)=0,
\qquad
\operatorname{Lip}(u(\cdot,\omega))\le L,
\qquad
H(x,Du(x,\omega),\omega)\le\lambda
\quad\text{a.e.}x.
\]
For each fixed $h\in\mathbb R^n$, 
\begin{equation}
\label{eq:reconstructed-cocycle}
u(x+h,\omega)-u(h,\omega)
=u(x,\tau_h\omega)
\qquad\text{for all }x\in\mathbb R^n, \quad \mathbb P\text{-a.s.}.
\end{equation}
Moreover, there exists a deterministic vector
$p\in\mathbb R^n$, with $|p|\le L$, such that
\[
\mathbb E[u(x,\cdot)]=p\cdot x
\qquad\text{for all }x\in\mathbb R^n.
\]
\end{lemma}

\begin{proof}We prove this Lemma for 3 steps.

\proofstep{1}{Using Mazur Theorem to get the pointwise convergence.}

Choose a countable dense set $\{x_m:m\ge1\}$ in $\mathbb R^n$. Since $\operatorname{Lip}(u_j(\cdot,\omega))\le L$, we have
\[
|u_j(x,\omega)|
=|u_j(x,\omega)-u_j(0,\omega)|
\le L|x|.
\]
For any $x_m$ in the countable dense set, we have $u_j(x_m,\cdot)\in L^2(\Omega)$. Set a Hilbert space
\[
\mathscr H:=\ell^2\bigl(L^2(\Omega)\bigr)
\]

Consider the vectors
\[
 U_j=\left(
       2^{-m/2}\frac{u_j(x_m,\cdot)}{1+|x_m|}
      \right)_{m\ge1}
\]
are bounded in $\mathscr H$, because
$|u_j(x_m,\omega)|\le L|x_m|$.  Hence we may extract a subsequence that converges weakly to $U$ in \(\mathscr H\).

Using a similar proof of Lemma ~\ref{rand:closed-constraints}, Mazur's theorem gives finite convex combinations of its
tails converging strongly to the weak limit $U$ in $\mathscr H$. The coefficients are independent of $\omega$ because the convex
combinations are taken in the Hilbert space of random variables.

For each $k\ge1$, write
\[
V_k=\sum\limits_{\ell=k}^{N_k}\alpha_{k,\ell}U_{j_\ell},\qquad \alpha_{k,\ell}\ge0, \qquad \sum\limits_{\ell=k}^{N_k}\alpha_{k,\ell}=1,
\]
with 
\begin{equation}\label{eq:vk-u-estimate}
\|V_k-U\|_{\mathscr H}^2\le 2^{-k}.
\end{equation}
Define the random function 
\begin{equation}\label{ran-fun}
    v_k(x,\omega)=\sum\limits_{\ell=k}^{N_k}\alpha_{k,\ell}u_{j_\ell}(x,\omega)
\end{equation}
By \eqref{0.000}, we get $v_k(0,\omega)=0$ and $|v_k(x,\omega)-v_k(y,\omega)|\le L|x-y|$, where we have used $\sum_{\ell=k}^{N_k}\alpha_{k,\ell}=1$.

\proofstep{2}{From pointwise convergence to locally uniform convergence.}

Write $U=(U^{(m)})_{m\ge1}$, and choose measurable representatives
of its coordinates. For each $m\ge1$, define
\[
z_m(\omega)
:=2^{m/2}(1+|x_m|)U^{(m)}(\omega).
\]
Since \eqref{eq:vk-u-estimate}, we have, for every
fixed $m$,
\[
\mathbb E\left|v_k(x_m,\cdot)-z_m\right|^2
\le 2^m(1+|x_m|)^2\,2^{-k}.
\]
\[\implies
\sum_{k=1}^{\infty}
\mathbb E\left|v_k(x_m,\cdot)-z_m\right|^2<\infty.
\]
By the Monotone Convergence Theorem,
\[
\mathbb E\left[
\sum_{k=1}^{\infty}
|v_k(x_m,\cdot)-z_m|^2
\right]<\infty.
\]
\[
\implies\sum_{k=1}^{\infty}
|v_k(x_m,\omega)-z_m(\omega)|^2<\infty
\quad\text{almost surely},
\]
which implies
\[
v_k(x_m,\omega)\longrightarrow z_m(\omega)
\quad\text{almost surely}.
\]

Let $E_0\subset\Omega_{\mathrm{reg}}$ be a measurable set of probability one
on which \eqref{0.000} and the gradient constraint hold for all $j$. Set
\[
E:=E_0\cap\bigcap_{m=1}^\infty
\{\omega:v_k(x_m,\omega)\to z_m(\omega)\}.
\qquad \mathbb P(E)=1.
\]

Fix $\omega\in E$. For any $x\in\mathbb R^n$ and any point
$x_m$ of the dense set, the common Lipschitz bound gives
\begin{align*}
|v_k(x,\omega)-v_\ell(x,\omega)|
&\le |v_k(x,\omega)-v_k(x_m,\omega)|+|v_k(x_m,\omega)- v_\ell(x_m,\omega)|\\
&\quad +| v_\ell(x_m,\omega)-v_\ell(x,\omega)| \\
&\le 2L|x-x_m| + |v_k(x_m,\omega)-v_\ell(x_m,\omega)|.
\end{align*}

First choose $x_m$ sufficiently close to $x$, and then choose
$k,\ell$ sufficiently large. Since $(v_k(x_m,\omega))_k$
converges, this estimate shows that $(v_k(x,\omega))_k$ is
a Cauchy sequence in $\mathbb R$. We may therefore define
\[
u(x,\omega):=\lim_{k\to\infty}\mathbf1_E(\omega)v_k(x,\omega).
\]
Passing to the limit in the normalization and Lipschitz
inequalities yields
\begin{equation}
\label{uLip}
u(0,\omega)=0,
\qquad
|u(x,\omega)-u(y,\omega)|
\le L|x-y|
\quad\text{for all }x,y\in\mathbb R^n.
\end{equation}

It remains to show that the convergence is locally uniform.
Let $K\subset\mathbb R^n$ be compact and let $r>0$.
By density and compactness, there exist finitely many points
$x_{m_1},\ldots,x_{m_M}$ such that every $x\in K$ lies within
distance $r$ of at least one of them. Using the Lipschitz
bounds for both $v_k$ and $u$, we obtain
\[
\sup_{x\in K}|v_k(x,\omega)-u(x,\omega)|
\le
2Lr+
\max_{1\le\nu\le M}
|v_k(x_{m_\nu},\omega)-u(x_{m_\nu},\omega)|.
\]
The maximum on the right tends to zero, since it involves
only finitely many points.
Letting $r\to 0$ proves that
\[
v_k(\cdot,\omega)\longrightarrow u(\cdot,\omega)
\quad\text{locally uniformly in }\mathbb R^n \quad \mathbb{P} \text{-almost surely}.
\]

\proofstep{3}{Prove that the limit satisfies the energy-level constraint, stationary increments, and expectation properties.}

For all $j$, 
\[
H(x,Du_j(x,\omega),\omega)\le\lambda
\quad\text{a.e }x\quad \mathbb P \text{-a.s. }
\]
Fix $\omega\in E$.
By the definition of $v_k$,
\[
Dv_k(x,\omega)
=
\sum_{\ell=k}^{N_k}
\alpha_{k,\ell}Du_{j_\ell}(x,\omega)
\quad\text{for almost every }x.
\]
By Proposition~\ref{rand:subsolution-closure}\textup{(iii)},
each finite convex combination $v_k$ belongs to
$\mathcal S_\lambda(\omega)$. Hence
\[
H(x,Dv_k(x,\omega),\omega)\le\lambda
\quad\text{for almost every }x.
\]
Lemma~\ref{rand:closed-constraints} yields
\[
H(x,Du(x,\omega),\omega)\le\lambda
\quad\text{for almost every }x,
\quad\mathbb P\text{-almost surely}.
\]

We next show that the limiting function has exact stationary
increments.
Fix $h\in\mathbb R^n$ and $r>0$, and write
\[
\delta_j(h,r)
:=
\operatorname*{ess\,sup}_{\omega\in\Omega}
\sup_{|x|\le r}
\left|
u_j(x+h,\omega)-u_j(h,\omega)
-u_j(x,\tau_h\omega)
\right|.
\]
By continuity, the inner supremum may be taken over
$\{x\in\mathbb Q^n:|x|\le r\}$ almost surely.
By assumption \eqref{eq:approximate-cocycle-defect},
\[
\delta_j(h,r)\longrightarrow0
\qquad\text{as }j\to\infty.
\]
Note that
\[
\begin{aligned}
&v_k(x+h,\omega)-v_k(h,\omega)-v_k(x,\tau_h\omega)\\
&\quad=
\sum_{\ell=k}^{N_k}\alpha_{k,\ell}
\bigl[
u_{j_\ell}(x+h,\omega)-u_{j_\ell}(h,\omega)
-u_{j_\ell}(x,\tau_h\omega)
\bigr].
\end{aligned}
\]
Consequently, for every fixed $h$ and $r$, almost surely,
\begin{equation}
\label{deltato0}
\begin{aligned}
&\sup_{|x|\le r}
\left|
v_k(x+h,\omega)-v_k(h,\omega)
-v_k(x,\tau_h\omega)
\right|\\
&\qquad\le
\sum_{\ell=k}^{N_k}
\alpha_{k,\ell}\delta_{j_\ell}(h,r)\le
\sup_{\ell\ge k}\delta_{j_\ell}(h,r)
\longrightarrow0.
\end{aligned}
\end{equation}
The use of tail convex combinations ensures that all terms
appearing in the last convex average have small defects
when $k$ is sufficiently large.

Recall that the almost-sure locally uniform convergence
holds on a measurable set $E$ with $\mathbb P(E)=1$.
Since $\tau_h$ preserves $\mathbb P$,
\[
\mathbb P(\tau_h^{-1}E)=\mathbb P(E)=1.
\]
Thus, on $E\cap\tau_h^{-1}E$, both convergences
\[
v_k(\cdot,\omega)\longrightarrow u(\cdot,\omega),
\qquad
v_k(\cdot,\tau_h\omega)
\longrightarrow u(\cdot,\tau_h\omega)
\]
hold locally uniformly.
For this fixed $h$, intersect $E\cap\tau_h^{-1}E$ with the full-measure
sets in \eqref{deltato0} for $r=1,2,\ldots$. Passing to the limit gives
\begin{equation}
\label{stationary-increment-identity}
u(x+h,\omega)-u(h,\omega)
=
u(x,\tau_h\omega)
\quad
\text{for all }x\in\mathbb R^n,\quad\mathbb P\text{-a.s.}
\end{equation}
This proves the stationary-increment identity for each fixed
$h$. 

Finally, we identify the mean increments.
\eqref{uLip} implies
\[
|u(x,\omega)|\le L|x|
\quad\mathbb P\text{-almost surely}.
\]
Hence $u(x,\cdot)$ is integrable for every fixed $x$, and we
may define
\[
m(x):=\mathbb E[u(x,\cdot)].
\]
Moreover,
\[
\begin{aligned}
|m(x)-m(y)|
\le
\mathbb E\bigl[|u(x,\cdot)-u(y,\cdot)|\bigr]\le L|x-y|.
\end{aligned}
\]
Thus $m$ is $L$-Lipschitz and continuous. Taking expectations in \eqref{stationary-increment-identity}
and using the probability-preserving property of $\tau_h$, we obtain
\[
m(x+h)-m(h)=m(x).
\]
It follows that there exists a deterministic vector
$p\in\mathbb R^n$ such that
\[
m(x)=p\cdot x
\qquad\text{for }x\in\mathbb R^n.
\]
Since $m(0)=0$ and $m$ is $L$-Lipschitz,
\[
|p\cdot x|=|m(x)|\le L|x|.
\]
Consequently,
\[
\mathbb E[u(x,\cdot)]=p\cdot x
\quad\text{for every }x\in\mathbb R^n,
\qquad |p|\le L.
\]
\end{proof}

\begin{lemma}
\label{rand:cocycle-sublinearity}
Let $u$ be a normalized random function with stationary increments
and deterministic Lipschitz constant $L$. Write
$\mathbb E u(x,\cdot)=p\cdot x$. On a set of probability one,
\begin{equation}\label{rand:cocycle-limit}
 \lim_{\varepsilon\downarrow0}\sup_{x\in K}
   |\varepsilon u(x/\varepsilon,\omega)-p\cdot x|=0
 \qquad\text{for every compact }K\subset\R^n.
\end{equation}
In particular every $\varphi\in\mathcal C$ is sublinear at infinity
almost surely.
\end{lemma}
\begin{proof}
\proofstep{1}{We first use Birkhoff Theorem to prove the pointwise convergence of $\frac{u(Nz,\omega)}N$ where $N \in \N$.}

Fix $z\in\mathbb R^n$. By stationary increments,
\[
u((k+1)z,\omega)-u(kz,\omega)
=
u(z,\tau_{kz}\omega).
\]
Since $k$ ranges over a countable set, these identities
hold simultaneously on a set of probability one.
Summing over $k=0,\ldots,N-1$ and using $u(0,\omega)=0$
gives
\begin{equation}
\label{eq:lem24-cocycle-sum}
u(Nz,\omega)
=
\sum_{k=0}^{N-1}u(z,\tau_{kz}\omega)
\qquad(N\ge1).
\end{equation}

Let $T=\tau_z$ and $f(\omega)=u(z,\omega)$.
The group property gives $T^k=\tau_{kz}$.
Moreover, $|f|\le L|z|$ almost surely, so
$f\in L^1(\Omega)$.
Applying Birkhoff's pointwise ergodic theorem to
\eqref{eq:lem24-cocycle-sum}, we obtain a measurable
random variable $\ell_z$ such that
\begin{equation}
\label{eq:lem24-random-limit}
\frac{u(Nz,\omega)}N
\longrightarrow\ell_z(\omega)
\qquad\mathbb P\text{-almost surely}.
\end{equation}

\proofstep{2}{prove the limit $\ell_z$ is independent of $\omega$ and $\ell_z=p\cdot z.$}

Fix $h\in\mathbb R^n$. Stationary increments and the
Lipschitz bound imply, almost surely,
\[
\begin{aligned}
&|u(Nz,\tau_h\omega)-u(Nz,\omega)|\\
&\quad=
|u(Nz+h,\omega)-u(h,\omega)-u(Nz,\omega)|\\
&\quad\le
|u(Nz+h,\omega)-u(Nz,\omega)|
+|u(h,\omega)|\\
&\quad\le2L|h|.
\end{aligned}
\]
Let $E_z$ be a probability-one set on which
\eqref{eq:lem24-random-limit} holds.
Probability preservation gives
\[
\mathbb P(E_z\cap\tau_h^{-1}E_z)=1.
\]
Thus the limits at $\omega$ and $\tau_h\omega$ both
exist almost surely. Dividing the preceding estimate
by $N$ and passing to the limit yields
\[
\ell_z(\tau_h\omega)=\ell_z(\omega)
\qquad\mathbb P\text{-almost surely}.
\]
This holds for every fixed $h$.
Ergodicity of the full $\mathbb R^n$-action therefore
implies that $\ell_z=c_z$ almost surely for a constant $c_z$ independent of $\omega$.

Next we want to get $c_z=p \cdot z.$ Since
\[
\left|\frac{u(Nz,\omega)}N\right|\le L|z|,
\]
we have
\[
c_z
=
\lim_{N\to\infty}
\frac{\mathbb E[u(Nz,\cdot)]}{N}
=
p\cdot z.
\]
Consequently,
\begin{equation}
\label{eq:lem24-integer-limit}
\frac{u(Nz,\omega)}N
\longrightarrow p\cdot z
\qquad\mathbb P\text{-almost surely}.
\end{equation}

\proofstep{3}{From $N\in\N$ to $\R$ in step 1.}

Let
$N=\lfloor t\rfloor$ for $t\ge1$.
The Lipschitz bound gives
\[
|u(tz,\omega)-u(Nz,\omega)|\le L|z||t-N| \le L|z|.
\]
Hence
\[
\frac{u(tz,\omega)}t
=
\frac Nt\,\frac{u(Nz,\omega)}N
+
\frac{u(tz,\omega)-u(Nz,\omega)}t.
\]
So $t^{-1}u(tz,\omega)\to p\cdot z$ as $t\to\infty$.
Equivalently,
\begin{equation}
\label{eq:lem24-pointwise-scaling}
\varepsilon u(z/\varepsilon,\omega)
\longrightarrow p\cdot z
\qquad \text{as }\varepsilon\to 0,
\quad\mathbb P\text{-almost surely}.
\end{equation}

\proofstep{4}{We use the density and Lipschitz property to extend the pointwise convergence to locally uniform convergence.}

Intersect the probability-one sets $E$ in
\eqref{eq:lem24-pointwise-scaling} over
$z\in\mathbb Q^n$.
Fix $\omega\in E$, and set
\[
f_\varepsilon(x)
:=
\varepsilon u(x/\varepsilon,\omega).
\]
Then
\[
|f_\varepsilon(x)-f_\varepsilon(y)|
\le L|x-y|.
\]
Also, $|p\cdot x|=|\mathbb E[u(x,\cdot)]|\le L|x|$,
so $|p|\le L$.

Let $K\subset\mathbb R^n$ be compact and $\eta>0$.
Choose finitely many rational points
$z_1,\ldots,z_M$ such that every $x\in K$ lies within
distance $\eta$ of at least one $z_i$.

For each $x\in K$, choose $i=i(x)$ with $|x-z_i|<\eta$. The Lipschitz bounds give
\begin{align*}
\sup_{x\in K}\bigl|f_\varepsilon(x)-p\cdot x\bigr|
&\le \sup_{x\in K} \Bigl(
|f_\varepsilon(x)-f_\varepsilon(z_i)|
+|f_\varepsilon(z_i) -p\cdot z_i|
+|p \cdot z_i - p \cdot x|
\Bigr) \\
&\le 2L\eta + \max_{1\le i\le M} |f_\varepsilon(z_i)-p\cdot z_i|.
\end{align*}

By \eqref{eq:lem24-pointwise-scaling},
\[
\limsup_{\varepsilon\downarrow0}
\sup_{x\in K}|f_\varepsilon(x)-p\cdot x|\le 2L\eta.
\]
Letting $\eta\downarrow0$ gives
\begin{equation}
\label{eq:lem24-local-uniform}
\lim_{\varepsilon\downarrow0}
\sup_{x\in K}
|\varepsilon u(x/\varepsilon,\omega)-p\cdot x|
=0.
\end{equation}

\proofstep{5}{We prove every $\varphi\in\mathcal C$ is sublinear at infinity
almost surely.}

Finally, if $\varphi\in\mathcal C$, its mean increments
vanish, so $p=0$.
Applying \eqref{eq:lem24-local-uniform} to the unit
sphere gives
\[
\sup_{|x|=1}
|\varepsilon\varphi(x/\varepsilon,\omega)|
\longrightarrow0.
\]
For $y\ne0$, take $\varepsilon=|y|^{-1}$ and
$x=y/|y|$. Then
\[
\frac{|\varphi(y,\omega)|}{|y|}
=
|\varepsilon\varphi(x/\varepsilon,\omega)|
\le
\sup_{|x|=1}
|\varepsilon\varphi(x/\varepsilon,\omega)|
\longrightarrow0
\qquad(|y|\to\infty).
\]
\end{proof}

\begin{lemma}[Cell energy on the unit cube]\label{QtoRn}
Let $Q=[0,1)^n$ and let $u$ be a jointly measurable random function
with stationary increments and a deterministic Lipschitz bound in $x$.
Then
\[
 \esssup_{(x,\omega)\in Q\times\Omega} H(x,D_xu(x,\omega),\omega)
 =
 \esssup_{(x,\omega)\in\R^n\times\Omega} H(x,D_xu(x,\omega),\omega).
\]
In particular, for each $p\in\R^n$ the value in
\eqref{rand:cell-definition} is unchanged if $\R^n$ is replaced by $Q$.
\end{lemma}
\begin{proof}
Put $F(x,\omega)=H(x,D_xu(x,\omega),\omega)$, taking a jointly
measurable representative of the gradient given by difference quotients.
For each $k\in\Z^n$, differentiating the stationary increment identity
in $x$ in the weak sense gives
\[
 D_xu(x+k,\omega)=D_xu(x,\tau_k\omega)
 \quad\text{for a.e. }(x,\omega)\in\R^n\times\Omega.
\]
By \eqref{rand:stationary-H}, $F(x+k,\omega)=F(x,\tau_k\omega)$
almost everywhere. Since $\tau_k$ preserves $\mathbb P$,
\[
 \esssup_{(Q+k)\times\Omega} F
 =\esssup_{Q\times\Omega}F(x,\tau_k\omega)
 =\esssup_{Q\times\Omega} F.
\]
Taking the supremum over the countable family of translates $Q+k$
proves the equality. Apply it to $u(x,\omega)=p\cdot x+\varphi(x,\omega)$
for each $\varphi\in\mathcal C$ and then take the infimum over
$\mathcal C$.
\end{proof}

\begin{proposition}
\label{rand:cell}
The stationary cell value
\[
 \HH(p)=\inf_{\varphi\in\mathcal C}
       \operatorname*{ess\,sup}_{(x,\omega)\in Q\times\Omega}
          H(x,p+D\varphi(x,\omega),\omega)
\]
is finite, lower semicontinuous, level convex, and coercive.
Every infimum is attained. The function $\HH$ has an attained finite
minimum, and every nonempty sublevel $\mathcal K_\lambda=\{\HH\le\lambda\}$
is compact and convex, with $\mathcal K_\lambda\subset\overline B_{R_\lambda}$.
\end{proposition}
\begin{proof}First, we want to prove $\HH(p)$ is finite.

Consider that $\varphi=0 \in \mathcal C$, so assumption
(A2) gives
\[
\overline H(p)
\le
\operatorname*{ess\,sup}_{Q\times\Omega}H(x,p,\omega)
\le M_{|p|+1}<+\infty.
\]

A separate argument is required to rule out the case where the infimum equals $-\infty$. To this purpose, we first establish a compactness result that will be used repeatedly in what follows.

Let $u_j$ be jointly measurable, normalized
stationary-increment functions with 
Lipschitz bounds, and write
\[
\mathbb E[u_j(x,\cdot)]=p_j\cdot x.
\]
Suppose their energies satisfy
\[
a_j:=
\operatorname*{ess\,sup}_{Q\times\Omega}
H(x,Du_j(x,\omega),\omega)
\le M<+\infty.
\]
By Lemma~\ref{QtoRn}, this bound extends
from $Q\times\Omega$ to $\mathbb R^n\times\Omega$.
Uniform coercivity therefore yields
\[
|Du_j(x,\omega)|\le R_M
\quad\text{for almost every }x,
\quad\mathbb P\text{-almost surely}.
\]
Consequently, almost surely,
\[
\operatorname{Lip}(u_j(\cdot,\omega))\le R_M,
\qquad
|u_j(x,\omega)|\le R_M|x|.
\]
Taking expectations shows that $|p_j|\le R_M$.

Since $\delta_j(h,r)=0$ for every $j$, we apply Lemma~\ref{rand:cocycle-compactness}
with $\lambda=M$ and $L=R_M$ to obtain
\[
v_k
=
\sum_{\ell=k}^{N_k}\alpha_{k,\ell}u_{j_\ell},
\qquad
\alpha_{k,\ell}\ge0,
\qquad
\sum_{\ell=k}^{N_k}\alpha_{k,\ell}=1,
\]
together with a jointly measurable, normalized
stationary-increment function $u$, such that
\begin{equation}
\label{eq:prop26-compactness}
v_k\longrightarrow u
\quad\text{almost surely locally uniformly in }\mathbb R^n.
\end{equation}
Both $v_k$ and $u$ have spatial Lipschitz constant at
most $R_M$.

Moreover, if $p_j\to p$, then
\begin{equation}
\label{eq:prop26-mean}
\mathbb E[u(x,\cdot)]=\lim_{k\to\infty}
\mathbb E[v_k(x,\cdot)]
=
\lim_{k\to\infty}\left(
\sum_{\ell=k}^{N_k}\alpha_{k,\ell}p_{j_\ell}
\right)\cdot x=p\cdot x,
\end{equation}

Suppose that $a_j\to a\in\mathbb R$. For $\delta>0$, choose $k_\delta$
such that $a_{j_\ell}\le a+\delta$ for $\ell\ge k_\delta$.
By Proposition~\ref{rand:subsolution-closure}\textup{(iii)}, for $k\ge k_\delta$,
\[
H(x,Dv_k(x,\omega),\omega)\le
\max_{k\le\ell\le N_k}a_{j_\ell}\le a+\delta
\quad\text{for a.e. }x,\quad\mathbb P\text{-a.s.}
\]
Using \eqref{eq:prop26-compactness} and the common
gradient bound, Lemma~\ref{rand:closed-constraints} gives
\[
H(x,Du(x,\omega),\omega)\le a+\delta
\quad\text{for almost every }x,
\quad\mathbb P\text{-almost surely}.
\]
Taking $\delta=1/m\downarrow0$, 
we conclude that
\begin{equation}
\label{eq:prop26-energy}
H(x,Du(x,\omega),\omega)\le a
\quad\text{for almost every }x,
\quad\mathbb P\text{-almost surely}.
\end{equation}

Now we prove $\HH(p)>-\infty$. We first claim that $a_j$ cannot tend to $-\infty$.
Otherwise, for each integer $N\ge1$, the same sequence $v_k$ in
\eqref{eq:prop26-compactness} satisfies
\[
H(x,Dv_k(x,\omega),\omega)\le\max_{k\le\ell\le N_k}a_{j_\ell}
\le -N\qquad(k\ge k_N)
\quad\text{a.e. in }\mathbb R^n\times\Omega.
\]
For the same limit $u$, Lemma~\ref{rand:closed-constraints} gives
\[
H(x,Du(x,\omega),\omega)\le-N
\quad\text{for almost every }x,
\quad\mathbb P\text{-almost surely}.
\]

Intersecting over $N$ and letting \(N\to\infty\), we obtain \(H(x,Du(x,\omega),\omega)=-\infty\) almost everywhere, which contradicts the hypothesis that $H$ is finite. 

If $\HH(p)=-\infty$, by the definition of the infimum, choose a minimizing sequence $\varphi_j\in\mathcal C$ such that
\[
\operatorname*{ess\,sup}_{Q\times\Omega}
H(x,p+D\varphi_j(x,\omega),\omega)
\longrightarrow -\infty.
\]
Set
\[
u_j(x,\omega)=p\cdot x+\varphi_j(x,\omega).
\]
Its energies satisfy
\[
a_j
\longrightarrow- \infty.
\]
This leads to a contradiction and we get $\HH(p)$ is finite.

Second, We now prove attainment at a fixed
$p\in\mathbb R^n$.

Choose $\varphi_j\in\mathcal C$ such that
\[
\HH(p)\le a_j:=
\operatorname*{ess\,sup}_{Q\times\Omega} H(x,p+D\varphi_j(x,\omega),\omega)
\le\HH(p)+\frac1j.
\]
Applying the compactness argument to this minimizing
sequence $u_j(x,\omega)=p\cdot x+\varphi_j(x,\omega)$, 
\eqref{eq:prop26-mean} and \eqref{eq:prop26-energy} yield
\[
\mathbb E[u(x,\cdot)]=p\cdot x,
\qquad
H(x,Du(x,\omega),\omega)\le\overline H(p)
\quad\text{almost everywhere}.
\]
Define
\[
\varphi(x,\omega):=u(x,\omega)-p\cdot x.
\]
This function is jointly measurable, normalized, and
has a deterministic Lipschitz bound.
Its mean increments vanish, and stationary increments
of $u$ give
\[
\begin{aligned}
\varphi(x+h,\omega)-\varphi(h,\omega)
&=u(x+h,\omega)-u(h,\omega)-p\cdot x\\
&=u(x,\tau_h\omega)-p\cdot x\\
&=\varphi(x,\tau_h\omega).
\end{aligned}
\]
Thus $\varphi\in\mathcal C$.
Since $p+D\varphi=Du$,
\[
\operatorname*{ess\,sup}_{Q\times\Omega}
H(x,p+D\varphi(x,\omega),\omega)
\le\overline H(p).
\]

Hence $\varphi$ attains the cell infimum.

Next to prove lower semicontinuity, let $p_j\to p$ and put
\[
a:=\liminf_{j\to\infty}\overline H(p_j).
\]
By the definition of lower semicontinuity , we just need to prove $\HH(p)\le a$.

If $a=+\infty$, it's trivial.
Otherwise, pass to a subsequence achieving this lower limit, and choose attained competitors
$\varphi_j\in\mathcal C$ at $p_j$.
The functions
\[
u_j(x,\omega)=p_j\cdot x+\varphi_j(x,\omega)
\]
have finite energies $\overline H(p_j)$ and, by the claim, $a>-\infty$.

For $a\in\mathbb R$, the compactness argument provides a limit $u$ satisfying
\eqref{eq:prop26-mean} and \eqref{eq:prop26-energy}.
Therefore $\varphi=u-p\cdot x$ belongs to $\mathcal C$
and has energy at most $a$, so
\[
\overline H(p)
\le a
=
\liminf_{j\to\infty}\overline H(p_j).
\]
This proves lower semicontinuity.

Next, for level convexity, take $p_1,p_2\in\mathbb R^n$ and
set
\[
\lambda
=
\max\{\overline H(p_1),\overline H(p_2)\}.
\]
Choose attained correctors $\varphi_1,\varphi_2 \in\mathcal C $.
Then $u_i=p_i\cdot x+\varphi_i$ belongs to
$\mathcal S_\lambda(\omega)$ almost surely.
For $t\in[0,1]$, set
\[
p_t=(1-t)p_1+tp_2,
\qquad
\varphi_t=(1-t)\varphi_1+t\varphi_2.
\]
We have $\varphi_t\in\mathcal C$, and
Proposition~\ref{rand:subsolution-closure}\textup{(iii)}
gives
\[
p_t\cdot x+\varphi_t
=
(1-t)u_1+tu_2
\in\mathcal S_\lambda(\omega)
\quad\text{almost surely}.
\]
Consequently,
\[
\overline H((1-t)p_1+tp_2)
\le
\max\{\overline H(p_1),\overline H(p_2)\}.
\]
Thus $\overline H$ is level convex and equivalently $\mathcal K_\lambda$ is convex.

Furthermore, we prove $\HH$ is coercive and $\mathcal K_\lambda$ is compact.

Let $p\in \mathcal K_\lambda$ and choose an attained corrector
$\varphi$ at $p$.
The normalized function $u=p\cdot x+\varphi$ satisfies, by Lemma~\ref{QtoRn},
\[
H(x,Du(x,\omega),\omega)\le\HH(p)\le\lambda
\qquad\text{for a.e. }(x,\omega)\in\mathbb R^n\times\Omega.
\]
Uniform coercivity (A3) gives
\[
|Du(x,\omega)|\le R_\lambda
\quad\text{almost everywhere},
\]
and therefore
\[
|u(x,\omega)|\le R_\lambda|x|.
\]
Taking expectations yields
\[
|p\cdot x|
=
|\mathbb E[u(x,\cdot)]|
\le R_\lambda|x|.
\]
Hence $|p|\le R_\lambda$, proving
\begin{equation}
\label{eq:prop26-sublevel-bound}
\mathcal K_\lambda\subset\overline B_{R_\lambda}.
\end{equation}
Every effective sublevel is closed by lower
semicontinuity, convex by level convexity, and bounded
by \eqref{eq:prop26-sublevel-bound}.
Thus every nonempty $\mathcal K_\lambda$ is compact.
Moreover, \eqref{eq:prop26-sublevel-bound} implies
\[
|p|>R_\lambda
\quad\Longrightarrow\quad
\overline H(p)>\lambda
\]
for every finite $\lambda$, which proves coercivity.

Finally, we prove the minimal can reach.

Put $\lambda_0=\overline H(0)\in\mathbb R$.
The set $\mathcal K_{\lambda_0}$ is nonempty and compact.
Since $\overline H$ is finite and lower semicontinuous,
it attains a finite minimum on this compact set, at some $p_*$.
Outside $\mathcal K_{\lambda_0}$, its values are bigger than
$\lambda_0$, and hence no smaller than
$\overline H(p_*)$.
Thus this is also the global minimum:
\[
c(H)
=
\min_{p\in\mathbb R^n}\overline H(p)
=
\overline H(p_*)\in\mathbb R.
\]
\end{proof}

\section{Action Functions and Stochastic Homogenization}
\label{rand:actions}

\subsection{Measurable Envelopes and the Admissible Energy Range}

For $R<\infty$, define the space of normalized globally $R$-Lipschitz functions
\[
 X_R=\bigl\{w\in C(\R^n):w(0)=0,\ |w(x)-w(y)|\le R|x-y|\text{ for all }x,y\in\R^n\bigr\}.
\]
Equipped with the topology of locally uniform convergence, $X_R$ is a compact metrizable Polish space by the Arzel\`a--Ascoli theorem, and point evaluation $(w,x)\mapsto w(x)$ is continuous on $X_R\times\R^n$.

\begin{proposition}
\label{rand:measurable-actions}
The admissibility set
\[
 \mathcal A:=\bigl\{(\omega,\lambda)\in\Omega_{\mathrm{reg}}\times\R:\mathcal S_\lambda(\omega)\ne\varnothing\bigr\}
\]
is Borel measurable in $\Omega\times\R$. On $\mathcal A\times\R^n\times\R^n$, the action map $(\omega,\lambda,x,y)\mapsto S_\lambda(x,y,\omega)$ is jointly Borel measurable, and for every $(\omega,\lambda)\in\mathcal A$ and $x,y\in\R^n$, the supremum defining $S_\lambda(x,y,\omega)$ is attained by some $w\in\mathcal S_\lambda(\omega)$ with $w(0)=0$.
\end{proposition}

\begin{proof}
Write $B_m:=B(0,m)$ for $m\in\mathbb N$.

\proofstep{1}{Place all normalized admissible functions
on a fixed energy strip in one compact space.}
Fix $L\in \N$, we first consider$\lambda\le L$. Set
\[
 Z_L:=\Omega_{\mathrm{reg}}\times(-\infty,L],
 \qquad X:=X_{R_L}.
\]
Since $\Omega_{\mathrm{reg}}$ is a Borel subset of $\Omega$, it is a standard Borel space.
Hence $Z_L$ is standard Borel. Let
\[
 X=X_{R_L}=\bigl\{w\in C(\mathbb R^n): w(0)=0,\ 
 |w(x)-w(y)|\le R_L|x-y|
 \text{ for all }x,y\in\mathbb R^n\bigr\}.
\]
With the topology of locally uniform convergence, $X$ is a compact metric
space by the Arzel\`a--Ascoli theorem, hence Polish.

For each $(\omega,\lambda)\in Z_L$, define
\[
 \Gamma_L(\omega,\lambda)
 :=\bigl\{w\in X:
 H(x,Dw(x),\omega)\le\lambda
 \text{ for almost every }x\in\mathbb R^n\bigr\}.
\]
By Proposition~\ref{rand:subsolution-closure}, we can easily get 
\begin{equation}\label{rand:prop31-normalized-class}
 \Gamma_L(\omega,\lambda)
 =\bigl\{w\in\mathcal S_\lambda(\omega):w(0)=0\bigr\}.
\end{equation}

It follows that,
\[
\Gamma_L(\omega,\lambda)
 \ne\varnothing\iff\mathcal S_\lambda(\omega)\ne\varnothing
\]
and, when $\Gamma_L(\omega,\lambda)\ne\varnothing$,
\[
S_\lambda(x,y,\omega)=\sup\limits_{w\in\mathcal{S}_\lambda(\omega)}(w(y)-w(x))=\sup\limits_{w\in\Gamma_L(\omega,\lambda)}(w(y)-w(x))
\]
\proofstep{2}{Construct a jointly Borel representative
of the gradient.}

For $i\in\{1,\ldots,n\}$ and $k\ge1$, let
\[
 d_{i,k}(w,x)
 :=k\bigl(w(x+k^{-1}e_i)-w(x)\bigr),
 \qquad (w,x)\in X\times\mathbb R^n.
\]
Then $d_{i,k}$ is continuous in $X\times\mathbb R^n$.

Let $E_i$ be the set of pairs $(w,x)$ for which
$(d_{i,k}(w,x))_{k\ge1}$ converges. Equivalently,
\[
 E_i
 =\bigcap_{r=1}^{\infty}
   \bigcup_{N=1}^{\infty}
   \bigcap_{k,\ell\ge N}
   \bigl\{(w,x):
   |d_{i,k}(w,x)-d_{i,\ell}(w,x)|\le 1/r\bigr\}.
\]
Hence $E_i$ is Borel. We may therefore define a Borel function on
$X\times\mathbb R^n$ by
\[
 D_i^*w(x):=
 \begin{cases}
  \displaystyle\lim_{k\to\infty}d_{i,k}(w,x),
      & (w,x)\in E_i,\\[4pt]
  0,  & (w,x)\notin E_i.
 \end{cases}
\]
It follows that $(w,x)\mapsto D^*w(x):=(D_1^*w(x),\ldots,D_n^*w(x))$
is jointly Borel. 

On the flip side, For each fixed $w\in X$, Rademacher's theorem
gives differentiability of $w$ at almost every $x$. Consequently,
\[
 D^*w(x)=Dw(x)
 \qquad\text{for almost every }x\in\mathbb R^n
 \quad\text{for each fixed }w\in X.
\]
\proofstep{3}{Express the gradient constraint as a Borel
condition.}

Let $\psi(s):=\min\{1,\max\{s,0\}\}$, satisfying $0\le\psi\le 1, \psi(t)=0\iff t\le 0$. For each $m\ge1$, set
\[
 I_m(\omega,\lambda,w)
 :=\int_{B_m}
     \psi\bigl(H(x,D^*w(x),\omega)-\lambda\bigr)\,dx,
 \qquad ((\omega,\lambda),w)\in Z_L\times X.
\]
The joint Borel measurability of $H$ and of $(w,x)\mapsto D^*w(x)$
makes the integrand a nonnegative Borel function of
$(\omega,\lambda,w,x)$. The parameter integral
$(\omega,\lambda,w)\mapsto I_m(\omega,\lambda,w)$ is therefore Borel.

Fix $(\omega,\lambda,w)$, we have
\[
 \begin{aligned}
 I_m(\omega,\lambda,w)=0
&\quad\Longleftrightarrow\quad \psi\bigl(H(x,D^*w(x),\omega)-\lambda\bigr)=0
\quad\text{a.e. in }B_m \\
 &\quad\Longleftrightarrow\quad
 H(x,D^*w(x),\omega)\le\lambda
 \quad\text{for almost every }x\in B_m\\
 &\quad\Longleftrightarrow\quad
 H(x,Dw(x),\omega)\le\lambda
 \quad\text{for almost every }x\in B_m.
 \end{aligned}
\]
 Since $\mathbb R^n=\bigcup_{m\ge1}B_m$,
the graph of the admissible correspondence is
\begin{equation}\label{rand:prop31-borel-graph}
 \begin{aligned}
 \mathcal G_L
 &:=\bigl\{((\omega,\lambda),w)\in Z_L\times X:
                 w\in\Gamma_L(\omega,\lambda)\bigr\}\\
 &=\bigcap_{m=1}^{\infty}
   \bigl\{((\omega,\lambda),w)\in Z_L\times X:
                 I_m(\omega,\lambda,w)=0\bigr\}.
 \end{aligned}
\end{equation}
In particular, $\mathcal G_L$ is Borel in $Z_L\times X$.

\proofstep{4}{Prove compactness of the sections and
measurability of the admissible parameter set.}

For $(\omega,\lambda)\in Z_L$, the section of $\mathcal G_L$ at $(\omega,\lambda)$ is
\[
(\mathcal G_L)_{(\omega,\lambda)}=\{w\in X : ((\omega,\lambda),w)\in\mathcal G_L\}=\Gamma_L(\omega,\lambda)
\]

We now show that
$\Gamma_L(\omega,\lambda)$ is compact. Because $X$ is compact, we only need to show that $\Gamma_L(\omega,\lambda)$ is closed in $X$.

Suppose
$w_j\in\Gamma_L(\omega,\lambda)$ and $w_j\to w$ locally uniformly.
Then $w(0)=0$, $\operatorname{Lip}(w)\le R_L$, and
\[
 H(x,Dw_j(x),\omega)\le\lambda
 \qquad\text{for almost every }x\in\mathbb R^n.
\]
By 
Lemma~\ref{rand:closed-constraints}, we have
\[
 H(x,Dw(x),\omega)\le\lambda
 \qquad\text{for almost every }x\in\mathbb R^n.
\]
Thus $w\in\Gamma_L(\omega,\lambda)$. As a result, each section $\Gamma_L(\omega,\lambda)$ is compact.

By \eqref{rand:prop31-normalized-class}, the projection of
$\mathcal G_L$ onto $Z_L$ is
\[
 \operatorname{proj}_{Z_L}\mathcal G_L
 =\bigl\{(\omega,\lambda)\in Z_L:
             \mathcal S_\lambda(\omega)\ne\varnothing\bigr\}
 =\mathcal A\cap Z_L.
\]
The Arsenin--Kunugui theorem
\cite[Theorem~18.18]{Kechris1995} applies because $Z_L$ is standard
Borel, $X$ is Polish, and the Borel set
\eqref{rand:prop31-borel-graph} has compact sections.
Consequently, $\mathcal A\cap Z_L$ is Borel.

\proofstep{5}{Prove attainment and joint measurability
of the action.}

Fix $(\omega,\lambda)\in\mathcal A\cap Z_L$ and
$x,y\in\mathbb R^n$. The section $\Gamma_L(\omega,\lambda)$ is
nonempty and compact. The functional $w\mapsto w(y)-w(x)$ is
continuous on $X$. Hence it attains its maximum on this section.
\begin{equation}\label{rand:prop31-action-maximum}
 S_\lambda(x,y,\omega)
 =\max_{w\in\Gamma_L(\omega,\lambda)}
       \bigl(w(y)-w(x)\bigr).
\end{equation}
In particular, the maximizing function satisfies $w(0)=0$, and the
value is finite because $|w(y)-w(x)|\le R_L|y-x|$.

To prove joint measurability, fix $r\in\mathbb Q$ and set
$Y_L:=Z_L\times\mathbb R^n\times\mathbb R^n$. Define
\[
 \mathcal G_{L,r}
 :=\bigl\{((\omega,\lambda,x,y),w)\in Y_L\times X:
       ((\omega,\lambda),w)\in\mathcal G_L,\quad
       w(y)-w(x)\ge r\bigr\}.
\]
Since $\mathcal G_L$ is Borel and $(w,x,y)\mapsto w(y)-w(x)$ is continuous,
$\mathcal G_{L,r}$ is Borel.

At each fixed $(\omega,\lambda,x,y)$,
its section in $w$ is
\[
 \begin{aligned}
(\mathcal G_{L,r})_{(\omega,\lambda,x,y)}&=\{w\in X: ((\omega,\lambda,x,y),w)\in\mathcal G_{L,r}\}\\
&=\{w\in X: ((\omega,\lambda),w)\in\mathcal G_L,\ w(y)-w(x)\ge r\}\\
&=
 \Gamma_L(\omega,\lambda)
 \cap\{w\in X:w(y)-w(x)\ge r\},
  \end{aligned}
\]
a closed subset of a compact set. Applying the same projection
theorem, now with parameter space $Y_L$, gives that
$\operatorname{proj}_{Y_L}\mathcal G_{L,r}$ is Borel.

By \eqref{rand:prop31-action-maximum}, this projection is exactly
\[
 \bigl\{(\omega,\lambda,x,y)\in
       (\mathcal A\cap Z_L)\times\mathbb R^n\times\mathbb R^n:
       S_\lambda(x,y,\omega)\ge r\bigr\}.
\]
To this end, on $(\mathcal A\cap Z_L)\times\R^n\times\R^n$, for all $a\in \R$, 
\[
\{S_\lambda(x,y,\omega)>a\}=\bigcup\limits_{r\in \Q,r>a}\operatorname{proj}_{Y_L}\mathcal G_{L,r}.
\]
So the action is jointly Borel
measurable on $(\mathcal A\cap Z_L)\times\mathbb R^n\times\mathbb R^n$.

Finally, each $Z_L$ is Borel in $\Omega\times\mathbb R$, and the
strips $Z_L$, $L\in\mathbb N$, cover
$\Omega_{\mathrm{reg}}\times\mathbb R$. Taking their countable union
shows that $\mathcal A$ is Borel in $\Omega\times\mathbb R$ and that
the action is jointly Borel measurable on
$\mathcal A\times\mathbb R^n\times\mathbb R^n$.
\end{proof}

\begin{proposition}
\label{rand:free-critical}
There exist a finite deterministic constant $c_{\mathrm f}\in\R$ and a translation-invariant Borel event $\Omega_f\subset\Omega_{\mathrm{reg}}$ with $\mathbb P(\Omega_f)=1$ such that, for every $\omega\in\Omega_f$ and every $\lambda\in\R$,
\[
 \mathcal S_\lambda(\omega)\ne\varnothing\quad\Longleftrightarrow\quad\lambda\ge c_{\mathrm f}.
\]
\end{proposition}

\begin{proof}
\smallskip
For each $\omega\in\Omega_{\mathrm{reg}}$, set
\begin{equation}\label{rand:sample-free-critical-value}
 c_{\mathrm f}(\omega)
 :=\inf\bigl\{q\in\mathbb Q:
           \mathcal S_q(\omega)\ne\varnothing\bigr\}.
\end{equation}
Consider that if $\lambda\le\nu$, then $\mathcal S_\lambda(\omega)\subset \mathcal S_\nu(\omega)$.

For each $a\in\mathbb R$, the definition gives
\[
 \bigl\{\omega\in\Omega_{\mathrm{reg}}:
              c_{\mathrm f}(\omega)<a\bigr\}
 =
 \bigcup_{\substack{q\in\mathbb Q\\ q<a}}
 \bigl\{\omega\in\Omega_{\mathrm{reg}}:
              \mathcal S_q(\omega)\ne\varnothing\bigr\}.
\]
Each set on the right is Borel by
Proposition~\ref{rand:measurable-actions}, and the union is
countable. 

Thus $c_{\mathrm f}(\cdot)$ is Borel measurable on
$\Omega_{\mathrm{reg}}$. Next we prove $c_{\mathrm f}(\omega)$ is a finite real number.

Fix $\omega\in\Omega_{\mathrm{reg}}$, according to $(A2)$, 
\[
\begin{aligned}
H(x,0,\omega)\le M_1\quad\text{for a.e. }x
&\implies 0\in \mathcal S_{M_1}(\omega)\subset\mathcal S_q(\omega)
\quad(q\in\Q,\ q>M_1)\\
&\implies c_{\mathrm f}(\omega)\le M_1<+\infty.
\end{aligned}
\]

Conversely, we now establish the reverse bound \(c_{\mathrm f}(\omega)>-\infty\). 

Suppose that $c_{\mathrm f}(\omega)=-\infty$. For every $j\ge1$,
there is a rational $q_j<-j$ such that
$\varnothing\ne\mathcal S_{q_j}(\omega)\subset\mathcal S_{-j}(\omega)$.
Choose
$w_j\in\mathcal S_{-j}(\omega)$ and assume $w_j(0)=0$.
We have
\[
H(x,Dw_j,\omega)\le -j \text{  }a.e.x
\].

By the coercivity bound in
Proposition~\ref{rand:subsolution-closure},
\[
 \operatorname{Lip}(w_j)\le R_{-j}\le R_0 .
\]
Thus $w_j\in X_{R_0}$ for all $j$. By compactness of $X_{R_0}$, a subsequence
$w_{j_k}$ converges locally uniformly to some $w\in X_{R_0}$.

$\forall N\in\N$ and sufficiently large $k$,
we have $j_k\ge N$, and therefore
\[
 H(x,Dw_{j_k}(x),\omega)\le -j_k\le -N
 \qquad\text{for almost every }x\in\mathbb R^n.
\]
We apply Lemma~\ref{rand:closed-constraints} to this tail at the
fixed energy level $-N$. Local uniform convergence and the common
gradient bound give
\[
 H(x,Dw(x),\omega)\le -N
 \qquad\text{for almost every }x\in\mathbb R^n.
\]
Taking the countable intersection over $N$ contradicts the finiteness of
$H(x,Dw(x),\omega)$ for almost every $x$. 

Consequently,
$b:=c_{\mathrm f}(\omega)$ is finite. We first claim that $\mathcal S_b(\omega)\ne\varnothing$.

For every $\lambda>b$, choose $q\in\Q$ with $b<q<\lambda$.
By \eqref{rand:sample-free-critical-value}, there exists $r\in\Q$ such that
\[
r<q,\qquad
\varnothing\ne\mathcal S_r(\omega)\subset\mathcal S_q(\omega)
\subset\mathcal S_\lambda(\omega).
\]

Choose a rational sequence $q_j\downarrow b$ with $q_j>b$ and normalized
functions $w_j\in\mathcal S_{q_j}(\omega)$.

Since $q_j\le q_1$, the functions $w_j$ all belong to
$X_{R_{q_1}}$. Extract a locally uniformly convergent subsequence
with limit $w\in X_{R_{q_1}}$. Applying
Lemma~\ref{rand:closed-constraints} along this subsequence, gives
\[
 H(x,Dw(x),\omega)\le c_\mathrm f(\omega)
 \qquad\text{for almost every }x\in\mathbb R^n.
\]
Hence $w\in\mathcal S_{c_{\mathrm f}(\omega)}(\omega)$, which proves the claim. Thus
\[\forall\lambda\ge c_\mathrm{f}(\omega) \implies \mathcal{S}_\lambda(\omega)\ne\varnothing
\].

Conversely, if $\mathcal{S}_\lambda(\omega)\ne\varnothing \text{ and }\lambda<c_\mathrm{f}(\omega)$, a rational number $q$ with
$\lambda<q<c_\mathrm{f}(\omega)$ would also be admissible. This contradicts
\eqref{rand:sample-free-critical-value}. We have therefore proved
\begin{equation}\label{rand:sample-admissible-levels}
 \mathcal S_\lambda(\omega)\ne\varnothing
 \quad\Longleftrightarrow\quad
 \lambda\ge c_{\mathrm f}(\omega)
 \qquad
 \bigl(\omega\in\Omega_{\mathrm{reg}},\ \lambda\in\mathbb R\bigr).
\end{equation}

Finally, we remove the dependence of \(c_{\mathrm f}\) on the environment and find a full-measure invariant Borel set.

Fix $z\in\mathbb R^n$ and $\omega\in\Omega_{\mathrm{reg}}$.
Since $\Omega_{\mathrm{reg}}$ is translation invariant,
$\tau_z\omega$ also belongs to $\Omega_{\mathrm{reg}}$.
For a normalized $w\in\mathcal S_\lambda(\omega)$, define
\[
 (T_z w)(x):=w(x+z)-w(z).
\]
Then $(T_z w)(0)=0$ and $D(T_z w)(x)=Dw(x+z)$ for almost every
$x$. By stationarity,
\[
 \begin{aligned}
 H\bigl(x,D(T_z w)(x),\tau_z\omega\bigr)
 &=H\bigl(x+z,Dw(x+z),\omega\bigr)\\
 &\le\lambda
 \qquad\text{for almost every }x\in\mathbb R^n.
 \end{aligned}
\]
Thus $T_z w \in \mathcal S_\lambda(\tau_z\omega)$. Applying the same argument
with $T_{-z}(T_z w)=w$. Hence 
\[
 c_{\mathrm f}(\tau_z\omega)=c_{\mathrm f}(\omega)
 \qquad
 \text{for every }z\in\mathbb R^n
 \text{ and every }\omega\in\Omega_{\mathrm{reg}}.
\]

Extend $c_{\mathrm f}(\cdot)$ by zero on
$\Omega\setminus\Omega_{\mathrm{reg}}$. Since
$\Omega_{\mathrm{reg}}$ is Borel and translation invariant,
the extension is a finite Borel function on $\Omega$ that is
invariant under every $\tau_z$. Ergodicity of the full
$\mathbb R^n$-action therefore gives a constant
$c_{\mathrm f}\in\mathbb R$ independent of $\omega$ such that
$c_{\mathrm f}(\omega)=c_{\mathrm f}$ almost surely.

Set
\[
 \Omega_f:=\bigl\{\omega\in\Omega_{\mathrm{reg}}:
                  c_{\mathrm f}(\omega)=c_{\mathrm f}\bigr\}.
\]
This is a Borel set with $\mathbb P(\Omega_f)=1$. Translation
invariance of $\Omega_{\mathrm{reg}}$ and of
$c_{\mathrm f}(\cdot)$ gives
$\tau_z^{-1}\Omega_f=\Omega_f$ for every $z\in\mathbb R^n$.
Finally, \eqref{rand:sample-admissible-levels} yields
\[
 \mathcal S_\lambda(\omega)\ne\varnothing
 \quad\Longleftrightarrow\quad
 \lambda\ge c_{\mathrm f}
 \qquad
 \text{for every }\omega\in\Omega_f
 \text{ and every }\lambda\in\mathbb R.
\]
\end{proof}

\begin{proposition}
\label{rand:envelope}
For every $\omega\in\Omega_f$, $\lambda\ge c_{\mathrm f}$ and $x\in\R^n$, the function $S_\lambda(x,\cdot,\omega)$ belongs to $\mathcal S_\lambda(\omega)$, vanishes at $x$, and satisfies
\begin{align}
 |S_\lambda(x,y,\omega)|&\le R_\lambda|y-x|,
 \label{rand:linear-action-bound}\\
 S_\lambda(x,y,\omega)&\le S_\lambda(x,z,\omega)+S_\lambda(z,y,\omega),
 \label{rand:triangle}\\
 |S_\lambda(x,y,\omega)-S_\lambda(x',y',\omega)|&\le R_\lambda\bigl(|x-x'|+|y-y'|\bigr),
 \label{rand:endpoint-lip}\\
 S_\lambda(x,y,\tau_z\omega)&=S_\lambda(x+z,y+z,\omega).
 \label{rand:covariance}
\end{align}
\end{proposition}

\begin{proof}
For fixed $x$, Proposition~\ref{rand:subsolution-closure}\textup{(iv)} gives
\[
S_\lambda(x,\cdot,\omega)=
\sup_{w\in\mathcal S_\lambda(\omega)}(w(\cdot)-w(x))
\in\mathcal S_\lambda(\omega),\qquad S_\lambda(x,x,\omega)=0.
\]
By Proposition~\ref{rand:subsolution-closure}, \eqref{rand:linear-action-bound}, \eqref{rand:triangle}, and~\eqref{rand:endpoint-lip} are immediate. Moreover, the translation bijection $w \to w(\cdot+z)$ between $\mathcal{S}_\lambda(\omega) \text{ and } \mathcal{S}_\lambda(\tau_z\omega) $ yields \eqref{rand:covariance}.
\end{proof}

\subsection{The Limiting Action}
\label{sec:random-shape}

We work on the invariant full-probability set $\Omega_f$ from Proposition~\ref{rand:free-critical} and extend $S_\lambda(x,y,\omega)$ by zero for $\omega\in\Omega\setminus\Omega_f$.

\begin{theorem}[Shape theorem at an admissible level]
\label{rand:shape}
Fix $\lambda\ge c_{\mathrm f}$. There exists a deterministic finite sublinear function $D_\lambda:\R^n\to\R$, with $D_\lambda(0)=0$ and Lipschitz constant at most $R_\lambda$, given by
\begin{equation}\label{rand:shape-expectation}
 D_\lambda(v)=\inf_{m\ge1}\frac{1}{m}\mathbb E\bigl[S_\lambda(0,mv,\cdot)\bigr]\qquad(v\in\R^n).
\end{equation}
Moreover, there exists a translation-invariant Borel event $\Omega_\lambda\subset\Omega_f$ with $\mathbb P(\Omega_\lambda)=1$ such that, for every $\omega\in\Omega_\lambda$ and every compact $K\subset\R^n\times\R^n$,
\begin{equation}\label{rand:shape-limit}
 \lim_{\eps\downarrow0}\sup_{(x,y)\in K}\Bigl|\eps S_\lambda(x/\eps,y/\eps,\omega)-D_\lambda(y-x)\Bigr|=0.
\end{equation}
\end{theorem}

\begin{proof}
Fix $\lambda\ge c_{\mathrm f}$, for simplicity, denote \(S:=S_\lambda\) and \(R:=R_\lambda\). We divide the proof in five steps. First, we prove the homogenization result for the distance function in one direction, and then extend it to all directions.

\proofstep{1}{Directional limits and determinism.}
Fix $v\in\mathbb Q^n$ and set
\[
 a_m(\omega):=S(0,mv,\omega),\qquad m\in\N.
\]
By Proposition~\ref{rand:measurable-actions}, each $a_m$ is Borel.
The triangle inequality \eqref{rand:triangle} and the covariance
identity \eqref{rand:covariance} give
\[
 \begin{aligned}
 a_{m+k}(\omega)
 &\le S(0,mv,\omega)+S(mv,(m+k)v,\omega)\\
 &=a_m(\omega)+a_k(\tau_{mv}\omega).
 \end{aligned}
\]
Moreover, \eqref{rand:linear-action-bound} gives
$|a_m(\omega)|\le Rm|v|$. Thus $a_m(\omega)$ satisfies
\[
  a_{m+k}(\omega)
 \le a_m(\omega)
    + a_k\bigl((\tau_v)^m\omega\bigr).
\]
Each $ a_m$ is integrable.
Kingman's subadditive ergodic theorem~\cite{Kingman1973} shows that \(a_m(\omega)/m\) converges almost surely, and the convergence also holds in \(L^1(\Omega_f)\). We denote
\[
 d_v(\omega):=\limsup_{m\to\infty}\frac{a_m(\omega)}{m},
\]
and obtain 
\[
 \mathbb E[d_v]
 =\inf_{m\ge1}\frac{1}{m}\mathbb E[S(0,mv,\cdot)].
\]

For each $z\in\mathbb R^n$ and $\omega\in\Omega_f$,
\eqref{rand:covariance} and \eqref{rand:endpoint-lip} imply
\begin{equation}\label{rand:direction-invariance}
 \begin{aligned}
 |a_m(\tau_z\omega)-a_m(\omega)|
 &=|S(z,z+mv,\omega)-S(0,mv,\omega)|\\
 &\le 2R|z|.
 \end{aligned}
\end{equation}
Dividing \eqref{rand:direction-invariance} by $m$ and taking $\limsup_{m\to\infty}$ gives 
\[d_v(\tau_z\omega)=d_v(\omega),\text{ }\forall z\in\R^n \text{ and }\omega\in\Omega_f. \].

By ergodicity of $\mathbb R^n$, 
$d_v$ is almost surely equal to a constant independent of $\omega$, which
we denote by $D(v)$. Hence
\[
 \frac{1}{m}S(0,mv,\omega)\longrightarrow D(v)
 \quad\text{almost surely},
 \qquad
 D(v)=\inf_{m\ge1}\frac{1}{m}\mathbb E[S(0,mv,\cdot)].
\]
For each fixed \(v\), the event in \(\Omega_f\) on which this convergence
holds is Borel and translation invariant by
\eqref{rand:direction-invariance}. Intersecting these events over
the countable set \(\mathbb Q^n\) gives an invariant Borel event
\(\widetilde\Omega_\lambda\subset\Omega_f\) of probability one.
Thus the convergence is almost surely.

\proofstep{2}{Sublinearity and the expectation formula
on $\mathbb R^n$.}
First, $D(0)=0$ because $S(0,0,\omega)=0$. For $v\in\mathbb Q^n$
and an integer $k\ge1$, the directional limit on
$\widetilde\Omega_\lambda$ gives
\[
 D(kv)
 =\lim_{m\to\infty}\frac{S(0,mkv,\omega)}{m}
 =k\lim_{m\to\infty}\frac{S(0,mkv,\omega)}{mk}
 =kD(v).
\]
Applying this identity to $v/k$ gives $D(v/k)=D(v)/k$.
It follows that $D(av)=aD(v)$ for every $a\in\Q$ with $a>0$.

For $u,v\in\mathbb Q^n$, the triangle inequality and covariance give
\[
 S(0,m(u+v),\omega)
 \le S(0,mu,\omega)+S(0,mv,\tau_{mu}\omega).
\]
Since $\tau_{mu}$ preserves $\mathbb P$, taking expectations and
dividing by $m$ gives
\[
 \frac{1}{m}\mathbb E[S(0,m(u+v),\cdot)]
 \le
 \frac{1}{m}\mathbb E[S(0,mu,\cdot)]
 +\frac{1}{m}\mathbb E[S(0,mv,\cdot)].
\]
Letting $m\to\infty$ and using the $L^1$ convergence from Step~1
yields $D(u+v)\le D(u)+D(v)$.

The Lipshcitz \eqref{rand:endpoint-lip} gives
\[
 \left|\frac{1}{m}S(0,mu,\omega)
       -\frac{1}{m}S(0,mv,\omega)\right|
 \le R|u-v|.
\]
Passing to the limit on $\widetilde\Omega_\lambda$ shows that
$|D(u)-D(v)|\le R|u-v|$ on $\mathbb Q^n$. By density, \(D\) extends to an \(R\)-Lipschitz sublinear operator on \(\mathbb R^n\).

Next, we identify
\[
\forall v\in\R^n, D(v)=\inf_{m\ge1}\frac{1}{m}\mathbb E[S(0,mv,\cdot)].
\]

Let $v\in\R^n$, consider that
\[
v \mapsto \frac{1}{m}\mathbb E[S(0,mv,\cdot)]
\]
have the same lipshcitz constant $R$, and 
\[
-R|v|\le\frac{1}{m}\mathbb E[S(0,mv,\cdot)]\le R|v|.
\]
Set
\[
F(v)=\inf_{m\ge1}\frac{1}{m}\mathbb E[S(0,mv,\cdot)]
\]
then $F$ is finite and $|F(u)-F(v)|\le R|u-v|$.

Approximating \(v\) by rational vectors \(q_k\in\mathbb Q^n\), we obtain
\[
q_k\to v \text{ and }D(q_k)=F(q_k).
\]
So
\begin{align*}
|D(v)-F(v)|
&\le |D(v)-D(q_k)|+|D(q_k)-F(q_k)|+|F(q_k)-F(v)|\\
&\le 2R|v-q_k|+\bigl|D(q_k)-F(q_k)\bigr|\to 0.
\end{align*}
Thus $\forall v\in \R^n , D(v)=F(v)$.

\proofstep{3}{Locally uniform convergence from the origin.}
Fix $\omega\in\widetilde\Omega_\lambda$ and $q\in\mathbb Q^n$.
For $t\ge1$, put $m=\lfloor t\rfloor$. By
\eqref{rand:endpoint-lip},
\[
 |S(0,tq,\omega)-S(0,mq,\omega)|
 \le R|t-m||q|\le R|q|.
\]
Since $m/t\to1$ and $m^{-1}S(0,mq,\omega)\to D(q)$, it follows
that $t^{-1}S(0,tq,\omega)\to D(q)$ almost surely as $t\to\infty$.

For this fixed $\omega$, define $F_t(q):=t^{-1}S(0,tq,\omega)$
for all $q\in\mathbb R^n$. The Lipschitz bound~\eqref{rand:endpoint-lip} yields
\[
 |F_t(q)-F_t(q')|
 \le \frac{R}{t}|tq-tq'|=R|q-q'|.
\]
Fix a finite radius $0<L<+\infty$ and let $\rho>0$. By compactness,
one can choose finitely many rational points $q_1,\ldots,q_J$
such that each $q\in\overline B_L(0)$ satisfies $|q-q_i|<\rho$
for some $i$. For such a choice of $i$, the Lipschitz bounds of
$F_t$ and $D$ give
\[
 \begin{aligned}
 |F_t(q)-D(q)|
 &\le |F_t(q)-F_t(q_i)|
     +|F_t(q_i)-D(q_i)|+|D(q_i)-D(q)|\\
 &\le 2R\rho+\max_{1\le j\le J}|F_t(q_j)-D(q_j)|\xrightarrow[t\to\infty]{}2R\rho.
 \end{aligned}
\]
Taking the supremum over $|q|\le L$ , then letting $t\to\infty$
and $\rho\downarrow0$, gives
\begin{equation}\label{rand:origin-uniform}
 \lim_{t\to\infty}\sup_{|q|\le L}
 \left|\frac{1}{t}S(0,tq,\omega)-D(q)\right|=0
 \qquad P\text{-almost surely} .
\end{equation}

We have thus obtained the homogenization result in a fixed direction. Our goal is to prove the corresponding result in an arbitrary direction, namely,
\[
 \lim_{t\to\infty}\sup_{(x,y)\in K}
 \left|\frac{1}{t}S(tx,ty,\omega)-D(y-x)\right|=0,
 \qquad P\text{-almost surely} .
\]
If we set $S(tx,ty,\omega)=S(0,t(y-x),\tau_{tx}\omega)$ and use the conclusion of one direction, we don't know what is $\tau_{tx}\omega$ as $t\to\infty$. We will deal with this problem by moving a good initial points and transfer the estimate to this good vertex with the triangle inequality in the following steps.

\proofstep{4}{Uniform convergence for moving initial
points.}

Write $Q_r=[-r,r]^n$. Fix $M\in\N$, and set $X,Y$ in $Q_{Mt}$, then
\[
\frac{|Y-X|}{t}\le 2\sqrt{n}M.
\]

For every $\eta>0$ and $\delta\in(0,1)$, Set $L=2\sqrt n\,M$ and for each
 $N\in\N$, define
\[
 A_N:=
 \left\{\omega\in\Omega_f:
   \sup_{t\ge N}\sup_{|q|\le L}
   \left|\frac{1}{t}S(0,tq,\omega)-D(q)\right|\le\eta
 \right\}.
\]
By continuity in $(t,q)$, the suprema can be taken over
$t\in\Q\cap[N,\infty)$ and $q\in\Q^n$ with $|q|\le L$.
Thus $A_N$ is a Borel set and increases with $N$. By \eqref{rand:origin-uniform},
$\widetilde\Omega_\lambda\subset\bigcup_{N\ge1}A_N$.
It follows that $\mathbb P(A_N)\uparrow1$. Choose $N$ so large that
\begin{equation}\label{rand:bad-probability}
 \mathbb P(A_N^c)
 <\frac12\left(\frac{\delta}{M+\delta}\right)^n .
\end{equation}

Apply the spatial pointwise ergodic theorem
\cite{Lindenstrauss2001} to the bounded Borel function
$\mathbf 1_{A_N^c}$ under the $\mathbb R^n$-action along the tempered F{\o}lner sequence $(Q_m)_{m\ge1}$. 
For $m=\lfloor T\rfloor$,
\[
 Q_m\subset Q_T\subset Q_{m+1},\qquad
 \frac{|Q_{m+1}|}{|Q_m|}=\left(1+\frac1m\right)^n\longrightarrow1.
\]
Ergodicity gives, on an event of probability one,
\[\lim_{T\to\infty}\frac{\bigl|\{z\in Q_T:\tau_z\omega\notin A_N\}\bigr|}{|Q_T|}=
 \lim_{T\to\infty}
 \frac{1}{|Q_T|}
 \int_{Q_T}\mathbf 1_{A_N^c}(\tau_z\omega)\,dz
 =\mathbb P(A_N^c).
\]

Taking $T=(M+\delta)t$ and using \eqref{rand:bad-probability},
we obtain, for all sufficiently large $t\ge N$,
\[
 \bigl|\{z\in Q_{(M+\delta)t}:\tau_z\omega\notin A_N\}\bigr|
 <\left(\frac{\delta}{M+\delta}\right)^n
     |Q_{(M+\delta)t}|
 =(2\delta t)^n .
\]

For every $X\in Q_{Mt}$, the cube $X+Q_{\delta t}\subset Q_{(M+\delta)t}$ and $|Q_{\delta t}|=(2\delta t)^n$.
It therefore contains a point $z\in X+Q_{\delta t}$ with $\tau_z\omega\in A_N$ satisfying
$|X-z|\le\sqrt n\,\delta t$.

Write $d=Y-X$.
Then $|d/t|\le2\sqrt n\,M=L$. Since $\tau_z\omega\in A_N$,
the definition of $A_N$ gives
\[
 |t^{-1}S(z,z+d,\omega)-D(d/t)|
 =|t^{-1}S(0,d,\tau_z\omega)-D(d/t)|
 \le\eta.
\]
The Lipshcitz property\eqref{rand:endpoint-lip}  gives
\[
 |S(X,Y,\omega)-S(z,z+d,\omega)|
 \le R\bigl(|X-z|+|Y-(z+d)|\bigr)=2R|X-z|.
\]
Combining the last two estimates gives
\[
 |S(X,Y,\omega)-D(Y-X)|
 \le (2R\sqrt n\,\delta+\eta)t
 \qquad (X,Y\in Q_{Mt}).
\]
Replacing $X,Y$ by $tx,ty$, dividing by $t$, we obtain
\[
 \sup_{x,y\in Q_M}
 \left|\frac{1}{t}S(tx,ty,\omega)-D(y-x)\right|
 \le 2R\sqrt n\,\delta+\eta
\]
for all sufficiently large $t$. Taking the countable intersection for $M\ge1$
and $\delta=\eta=1/k$, $k\ge2$, and then letting $k\to\infty$ gives
\begin{equation}\label{rand:cube-shape}
 \lim_{t\to\infty}\sup_{x,y\in Q_M}
 \left|\frac{1}{t}S(tx,ty,\omega)-D(y-x)\right|=0
 \qquad\text{for every integer }M\ge1.
\end{equation}

\proofstep{5}{The invariant Borel event and the shape
limit.}
Define $\Omega_\lambda$ to be the set of all $\omega\in\Omega_f$
satisfying \eqref{rand:cube-shape} for every integer $M\ge1$.
By Step~4, $\mathbb P(\Omega_\lambda)=1$.

For fixed $M$, write
\[
 G_M(t,\omega):=
 \sup_{x,y\in Q_M}
 \left|\frac{1}{t}S(tx,ty,\omega)-D(y-x)\right|.
\]
By continuity, the supremum may be taken over $x,y\in Q_M\cap\Q^n$, and
\[
\Omega_\lambda=\bigcap_{M\ge1}\left\{\omega\in\Omega_f:
\inf_{N\ge1}\sup_{t\in\Q,\ t\ge N}G_M(t,\omega)=0\right\}.
\]
Thus $\Omega_\lambda$ is Borel.

Then for every $z\in\mathbb R^n$ and $\omega\in\Omega_f$,
we have
\[
 \begin{aligned}
 |G_M(t,\tau_z\omega)-G_M(t,\omega)|
 &\le \sup_{x,y\in Q_M}
       \frac{1}{t}|S(tx+z,ty+z,\omega)-S(tx,ty,\omega)|\\
 &\le \frac{2R|z|}{t}.
 \end{aligned}
\]
Thus $\omega$ satisfies \eqref{rand:cube-shape} if and only if
$\tau_z\omega$ does. Since $\Omega_f$ is translation invariant,
$\tau_z^{-1}\Omega_\lambda=\Omega_\lambda$ for every
$z\in\mathbb R^n$.

Every compact $K\subset\mathbb R^n\times\mathbb R^n$ is contained
in $Q_M\times Q_M$ for some integer $M\ge1$. Restricting
\eqref{rand:cube-shape} to $K$ and setting $t=\varepsilon^{-1}$
gives \eqref{rand:shape-limit}. We finish the proof.
\end{proof}

\begin{remark}
    Theorem~\ref{rand:shape} shows that \(\Omega_\lambda\) is defined only after \(\lambda\ge c_{\mathrm f}\) is chosen, and that \(\mathbb P(\Omega_\lambda)=1\). Thus the full-measure event may depend on \(\lambda\). What we aim to prove is a statement for an environment independent of \(\lambda\); this will be addressed in the next section.
\end{remark}
\subsection{Energy Dependence and a Common Event for All Levels}
\label{sec:random-energy}

Monotonicity of $\lambda\mapsto\mathcal S_\lambda(\omega)$ implies $S_\lambda(x,y,\omega)\le S_\mu(x,y,\omega)$ and $D_\lambda(v)\le D_\mu(v)$ whenever $c_{\mathrm f}\le\lambda\le\mu$.

\begin{proposition}
\label{rand:right-continuity}
Let $\lambda_j\downarrow\lambda\ge c_{\mathrm f}$. For every $\omega\in\Omega_f$ and $x,y\in\R^n$, $S_{\lambda_j}(x,y,\omega)\downarrow S_\lambda(x,y,\omega)$, and $D_{\lambda_j}\downarrow D_\lambda$ locally uniformly on $\R^n$.
\end{proposition}

\begin{proof}
The proof is simple. First, by monotonicity and boundedness, we obtain the pointwise limit. Then, by the Arzel\`a--Ascoli theorem, we extract a locally uniformly convergent subsequence \(w_j\). Applying the closedness property in Lemma~\ref{rand:closed-constraints} yields the claim.

On the one hand, let $\lambda_j\downarrow\lambda\ge c_{\mathrm f}$. Fix $\omega\in\Omega_f$ and $x,y\in\mathbb R^n$. Monotonicity gives
\[
 S_\lambda(x,y,\omega)
 \le S_{\lambda_{j+1}}(x,y,\omega)
 \le S_{\lambda_j}(x,y,\omega).
\]
Thus $S_{\lambda_j}(x,y,\omega)$ decreases to a finite limit $s$
with $s\ge S_\lambda(x,y,\omega)$.

By Proposition~\ref{rand:measurable-actions}, for each $j\ge1$
there is a normalized maximizer $w_j\in\mathcal S_{\lambda_j}(\omega)$
such that
\[
 w_j(0)=0,\qquad
 w_j(y)-w_j(x)=S_{\lambda_j}(x,y,\omega).
\]
The bound $\operatorname{Lip}(w_j)\le R_{\lambda_j}\le R_{\lambda_1}$
places all these functions in the compact space $X_{R_{\lambda_1}}$.
We may therefore choose a subsequence $(w_{j_k})$ that converges
locally uniformly to some $w\in X_{R_{\lambda_1}}$. 

Applying
Lemma~\ref{rand:closed-constraints} gives
\[
 H(z,Dw(z),\omega)\le\lambda
 \qquad\text{for almost every }z\in\mathbb R^n.
\]
Hence $w\in\mathcal S_\lambda(\omega)$. 
\[
 \implies s=\lim_{k\to\infty} S_{\lambda_{j_k}}(x,y,\omega)
   =w(y)-w(x)\le S_\lambda(x,y,\omega).
\]
So
\[
 S_{\lambda_j}(x,y,\omega)\downarrow S_\lambda(x,y,\omega).
\]

On the other hand, for every $v\in\mathbb R^n$ and an integer $m\ge1$. By Step~1,
\[
 S_{\lambda_j}(0,mv,\omega)\downarrow S_\lambda(0,mv,\omega)
 \qquad\text{for every }\omega\in\Omega_f.
\]
The estimate \eqref{rand:linear-action-bound} gives the common
bound
\[
 |S_{\lambda_j}(0,mv,\omega)|\le R_{\lambda_1}m|v|.
\]
Dominated convergence therefore yields
\[
 \inf_{j\ge1}\frac{1}{m}\mathbb E[S_{\lambda_j}(0,mv,\cdot)]
 =\frac{1}{m}\mathbb E[S_\lambda(0,mv,\cdot)].
\]
Here we used monotonicity in $j$ to identify the limit with the
infimum.

Using \eqref{rand:shape-expectation} and the monotonicity of $D_{\lambda_j}(v)$, we obtain
\[
 \begin{aligned}
 \lim_{j\to\infty}D_{\lambda_j}(v)
 &=\inf_{j\ge1}D_{\lambda_j}(v)\\
 &=\inf_{j\ge1}\inf_{m\ge1}
      \frac{1}{m}\mathbb E[S_{\lambda_j}(0,mv,\cdot)]\\
 &=\inf_{m\ge1}\inf_{j\ge1}
      \frac{1}{m}\mathbb E[S_{\lambda_j}(0,mv,\cdot)]\\
 &=\inf_{m\ge1}\frac{1}{m}\mathbb E[S_\lambda(0,mv,\cdot)]\\
 &=D_\lambda(v).
 \end{aligned}
\]

By Theorem~\ref{rand:shape}, the functions $D_{\lambda_j}$ and
$D_\lambda$ all have Lipschitz constant at most $R_{\lambda_1}$.

Let $B\subset\mathbb R^n$ be compact and fix $\rho>0$. Choose
finitely many points $v_1,\ldots,v_J$ such that every $v\in B$
is within distance $\rho$ of some $v_i$. The common Lipschitz
bound gives
\[
 \sup_{v\in B}|D_{\lambda_j}(v)-D_\lambda(v)|
 \le 2R_{\lambda_1}\rho
   +\max_{1\le i\le J}|D_{\lambda_j}(v_i)-D_\lambda(v_i)|.
\]
Letting $j\to\infty$ and then $\rho\downarrow0$ gives
$D_{\lambda_j}\downarrow D_\lambda$ locally uniformly on
$\mathbb R^n$.
\end{proof}

\begin{theorem}[One invariant event for every admissible energy]
\label{rand:all-levels}
There exists a translation-invariant Borel event $\Omega_*\subset\Omega_f$ with $\mathbb P(\Omega_*)=1$ such that for every $\omega\in\Omega_*$, every $\lambda\ge c_{\mathrm f}$, and every compact $K\subset\R^n\times\R^n$,
\begin{equation}\label{rand:all-level-shape}
 \lim_{\eps\downarrow0}\sup_{(x,y)\in K}\Bigl|\eps S_\lambda(x/\eps,y/\eps,\omega)-D_\lambda(y-x)\Bigr|=0.
\end{equation}
\end{theorem}

\begin{proof}
The idea of the proof is as follows. We choose a countable set of levels \(\lambda\), apply Theorem~\ref{rand:shape} to each of them, and take the intersection. Using Proposition~\ref{rand:right-continuity} and monotonicity, we then extend the conclusion to the remaining levels.

For each $q\in\mathbb Q^n$, the function
$\lambda\mapsto D_\lambda(q)$ on $[c_{\mathrm f},\infty)$ is
nondecreasing and, by Proposition~\ref{rand:right-continuity},
right-continuous. For each $\lambda>c_{\mathrm f}$, its left limit
\[
 D_{\lambda-}(q)
 :=\lim_{\mu\uparrow\lambda}D_\mu(q)
\]
exists. Let
\[
 J_q:=\{\lambda>c_{\mathrm f}:
               D_{\lambda-}(q)<D_\lambda(q)\}
\]

We claim that $J_q$ is countable. 

Indeed, if $\lambda,\mu\in J_q$ and
$\lambda<\mu$, monotonicity gives $D_\lambda(q)\le D_{\mu-}(q)$.
Thus the nonempty open intervals
\[
 \bigl(D_{\lambda-}(q),D_\lambda(q)\bigr),
 \qquad \lambda\in J_q,
\]
are pairwise disjoint. Each contains a rational number, and
consider a rational number associated with each open interval. Thus $J_q$ is countable.
Moreover,
\[
 J:=\bigcup_{q\in\mathbb Q^n}J_q,
 \qquad
 E:=\bigl(\mathbb Q\cap(c_{\mathrm f},\infty)\bigr)
     \cup J\cup\{c_{\mathrm f}\}
\]
are countable. The set $E$ is independent of environment $\omega$  because
$c_{\mathrm f}$ and the functions $D_\lambda$ are deterministic.

For every $\mu\in E$, let $\Omega_\mu\subset\Omega_f$ be the
invariant Borel set supplied by Theorem~\ref{rand:shape}. Set
\[
 \Omega_*:=\bigcap_{\mu\in E}\Omega_\mu .
\]
This is a Borel subset of $\Omega_f$. By countable subadditivity,
\[
 \mathbb P(\Omega\setminus\Omega_*)
 \le\sum_{\mu\in E}\mathbb P(\Omega\setminus\Omega_\mu)=0.
\]
For every $z\in\mathbb R^n$, invariance of each $\Omega_\mu$ gives
\[
 \tau_z^{-1}\Omega_*
 =\bigcap_{\mu\in E}\tau_z^{-1}\Omega_\mu
 =\bigcap_{\mu\in E}\Omega_\mu=\Omega_*.
\]
Thus, for each $\omega\in\Omega_*$, the action function's homogenization result holds in $E$, including the critical level $c_{\mathrm f}$.

Fix $\omega\in\Omega_*$ and suppose now that $\lambda\in[c_{\mathrm f},\infty)\setminus E$. Then $\lambda>c_{\mathrm f}$,
and there exists $a_j,b_j\in\Q\cap(c_\mathrm f,+\infty)\subset E$ such that
\[
 c_{\mathrm f}<a_j<\lambda<b_j,\qquad
 a_j\uparrow\lambda,\quad b_j\downarrow\lambda.
\]
For every $q\in\mathbb Q^n$, the condition $\lambda\notin J_q$
gives
\[
 D_{a_j}(q)\uparrow D_{\lambda-}(q)=D_\lambda(q).
\]
Proposition~\ref{rand:right-continuity} also gives
$D_{b_j}(q)\downarrow D_\lambda(q)$.

Since $a_j<\lambda<b_j\le b_1$, then 
$D_{a_j}$, $D_{b_j}$, and $D_\lambda$ have a common Lipschitz
bound $R_{b_1}$. 
For all compact $B\subset\mathbb R^n$ and $\rho>0$. Choose rational
points $q_1,\ldots,q_I$ such that every $v\in B$ is within
distance $\rho$ of some $q_i$. We have
\[
 \sup_{v\in B}|D_{a_j}(v)-D_\lambda(v)|
 \le 2R_{b_1}\rho
   +\max_{1\le i\le I}|D_{a_j}(q_i)-D_\lambda(q_i)|.
\]
\[
 \sup_{v\in B}|D_{b_j}(v)-D_\lambda(v)|
 \le 2R_{b_1}\rho
   +\max_{1\le i\le I}|D_{b_j}(q_i)-D_\lambda(q_i)|.
\]
Letting $j\to\infty$ and then
$\rho\downarrow0$ gives
\begin{equation}\label{rand:all-level-approximation}
 D_{a_j}\longrightarrow D_\lambda,\qquad
 D_{b_j}\longrightarrow D_\lambda
 \qquad\text{locally uniformly on }\mathbb R^n.
\end{equation}

Fix a nonempty compact set $K\subset\mathbb R^n\times\mathbb R^n$
and write
\[
 V_K:=\{y-x:(x,y)\in K\},\qquad
 F^\varepsilon_\mu(x,y)
 :=\varepsilon S_\mu(x/\varepsilon,y/\varepsilon,\omega).
\]
 For every fixed $j$
and every $\varepsilon>0$, monotonicity gives
\[
 F^\varepsilon_{a_j}(x,y)
 \le F^\varepsilon_\lambda(x,y)
 \le F^\varepsilon_{b_j}(x,y).
\]
So we have
\[
 \begin{aligned}
 &\sup_{(x,y)\in K}
    |F^\varepsilon_\lambda(x,y)-D_\lambda(y-x)|\\
 &\quad\le
 \max_{\mu\in\{a_j,b_j\}}
 \left(
   \sup_{(x,y)\in K}
      |F^\varepsilon_\mu(x,y)-D_\mu(y-x)|
   +\sup_{v\in V_K}|D_\mu(v)-D_\lambda(v)|
 \right).
 \end{aligned}
\]
Since $\omega\in\Omega_*$ and $a_j,b_j\in E$, letting $\varepsilon\downarrow0$
first and then $j\to\infty$ in view of \eqref{rand:all-level-approximation}, we get
\[
 \limsup_{\varepsilon\downarrow0}
 \sup_{(x,y)\in K}|F^\varepsilon_\lambda(x,y)-D_\lambda(y-x)|
 =0.
\]
This proves
\eqref{rand:all-level-shape} at $\lambda$.

Since $\omega\in\Omega_*$, $\lambda\ge c_{\mathrm f}$, and $K$
were arbitrary, the same invariant Borel event $\Omega_*$ works
for every admissible energy and every compact set of endpoints.
\end{proof}

\section{Effective Sublevels and Proof of the Main Theorem}
\label{sec:reconstruction}

\begin{proposition}[Exact polar identification]
\label{prop:polar-identification}
For every $\lambda\ge c_{\mathrm f}$, the effective sublevel $\mathcal K_\lambda=\{p\in\R^n:\HH(p)\le\lambda\}$ is nonempty and
\begin{equation}\label{eq:exact-stochastic-polar}
 D_\lambda(v)=\max_{p\in \mathcal K_\lambda}p\cdot v=\HH_\lambda^*(v),\qquad \mathcal K_\lambda=\bigl\{p\in\R^n:p\cdot v\le D_\lambda(v)\text{ for all }v\in\R^n\bigr\}.
\end{equation}
\end{proposition}

\begin{proof}
Fix $\lambda\ge c_{\mathrm f}$ and set $S=S_\lambda$ and
$L=R_\lambda$. Our goal is to identify $D_\lambda$ as the support
function of $\mathcal K_\lambda$ and recover $\mathcal K_\lambda$ from $D_\lambda$.
Since \(D_\lambda\) is sublinear, for $v\ne0$ we write \(v=|v|\cdot\frac{v}{|v|}\) and reduce to proving $D_\lambda(e)=\max\limits_{p\in \mathcal K_\lambda}p\cdot e$ for every
unit vector $e\in\mathbb R^n$. That is
\begin{align*}
 \textup{(i)}\quad
 &p\cdot e\le D_\lambda(e)
       &&\text{for every }p\in \mathcal K_\lambda,\\
 \textup{(ii)}\quad
 &p_e\cdot e=D_\lambda(e)
       &&\text{for some }p_e\in \mathcal K_\lambda.
\end{align*}
Indeed, \textup{(ii)} gives $\mathcal K_\lambda\ne\varnothing$. Thus \textup{(i)} and
\textup{(ii)} imply both identities in
\eqref{eq:exact-stochastic-polar} by $D_\lambda(0)=0$ and the separation theorem for compact convex sets. We first prove \textup{(i)}, then prove the existence of $\mathcal K_\lambda$. Finally we identify the point as the one we are looking for. 

Fix a unit vector $e$ and suppose $p\in \mathcal K_\lambda$.
By Proposition~\ref{rand:cell}, there is an attained corrector
$\varphi\in\mathcal C$ at $p$. The equivalence between the cell
energy on $Q\times\Omega$ and on $\mathbb R^n\times\Omega$
gives
\[
 u_p(x,\omega):=p\cdot x+\varphi(x,\omega)
 \in\mathcal S_\lambda(\omega)
 \qquad\text{for almost every }\omega.
\]
That means 
\[
H(x,Du_p(x,\omega),\omega)\le\lambda\quad\text{for a.e. }x, \qquad\text{for almost every }\omega.
\]

Since $\varphi(0,\omega)=0$ almost surely, for $t>0$,
\[
 tp\cdot e+\varphi(te,\omega)
 =u_p(te,\omega)-u_p(0,\omega)
 \le S(0,te,\omega).
\]
Divide by $t$. Lemma~\ref{rand:cocycle-sublinearity} gives
$t^{-1}\varphi(te,\omega)\to0$ almost surely, and
Theorem~\ref{rand:shape} gives
$t^{-1}S(0,te,\omega)\to D_\lambda(e)$ almost surely.

Passing to the limit proves \textup{(i)}.

To prove \textup{(ii)}, we seek a
normalized, jointly Borel random function $u$ with a deterministic
spatial Lipschitz bound and stationary increments such that
\[
 u(\cdot,\omega)\in\mathcal S_\lambda(\omega)
 \quad\text{almost surely},\qquad
 \mathbb E[u(x,\cdot)]=p_e\cdot x
 \quad\text{for all }x\in\mathbb R^n,\qquad
 \mathbb E[u(e,\cdot)]=D_\lambda(e).
\]
Then, for such a function we consider that
\[
 \varphi_e(x,\omega):=u(x,\omega)-p_e\cdot x
\]
is normalized, is globally Lipschitz 
and has stationary increments. It also satisfies
$\mathbb E[\varphi_e(x,\cdot)]=0$ for every $x$, so
$\varphi_e\in\mathcal C$. 

Since
$p_e+D\varphi_e=Du$ almost everywhere, 
\eqref{rand:cell-definition} gives $\overline H(p_e)\le\lambda$.
Thus $p_e\in \mathcal K_\lambda$, and the equality at $x=e$ gives
$p_e\cdot e=D_\lambda(e)$.

We construct $u$ and finish our proof in the next steps.

 For $T>1$, set
\[
 r_T:=\sqrt T,\qquad
 Q_T:=(-r_T,r_T)^{n-1}\subset e^\perp,\qquad
 A_T:=\{-se+z:0<s<T,\ z\in Q_T\}.
\]
Here $|Q_T|$ denotes the Hausdorff measure in $\R^{n-1}$, and
$|A_T|=T|Q_T|$. For $n=1$, put $Q_T=\{0\}$ and $|Q_T|=1$. Define
\begin{equation}\label{eq:cylinder-average}
 u_T(x,\omega)
 :=\frac{1}{|A_T|}\int_{A_T}
       \bigl(S(y,x,\omega)-S(y,0,\omega)\bigr)\,dy .
\end{equation}
We have
$u_T(0,\omega)=0$, and \eqref{rand:endpoint-lip} gives
\[
 |u_T(x,\omega)-u_T(x',\omega)|\le L|x-x'|,
 \qquad |u_T(x,\omega)|\le L|x|.
\]

Claim that $u_T(\cdot,\omega)\in\mathcal S_\lambda(\omega)$ for
every $\omega\in\Omega_f$. 

Fix $\omega\in\Omega_f$. As in Proposition~\ref{rand:measurable-actions}, take
the jointly Borel representative
\[
(D_xS)_i(y,x,\omega)=\lim_{m\to\infty}
m\bigl[S(y,x+e_i/m,\omega)-S(y,x,\omega)\bigr],
\]
with value zero if the limit does not exist. For each
$\zeta\in C_c^\infty(\mathbb R^n;\mathbb R^n)$, since $\int_{\R^n}\operatorname{div}\zeta\,dx=0$, Rademacher's theorem
and integration by parts in $x$ give
\[
 \begin{aligned}
 \int_{\mathbb R^n}u_T(x,\omega)\operatorname{div}\zeta(x)\,dx
 &=\frac{1}{|A_T|}\int_{A_T}\int_{\mathbb R^n}
       S(y,x,\omega)\operatorname{div}\zeta(x)\,dx\,dy\\
 &=-\int_{\mathbb R^n}
       \left(\frac{1}{|A_T|}\int_{A_T}D_xS(y,x,\omega)\,dy\right)
       \cdot\zeta(x)\,dx.
 \end{aligned}
\]
Thus
\[
 Du_T(x,\omega)=\frac{1}{|A_T|}\int_{A_T}D_xS(y,x,\omega)\,dy
 \qquad\text{for almost every }x\in\mathbb R^n.
\]

By Proposition~\ref{rand:envelope}, for each $y$ the function
$S(y,\cdot,\omega)$ belongs to $\mathcal S_\lambda(\omega)$.
Consequently,
$H(x,D_xS(y,x,\omega),\omega)\le\lambda$ for almost every $x$,
for each fixed $y$. By Fubini's theorem, for every $m\ge1$,
\[
 \int_{B_m}\int_{A_T}
 \mathbf1_{\{H(x,D_xS(y,x,\omega),\omega)>\lambda\}}\,dy\,dx=0.
\]
Thus for almost every $x\in\R^n$,
\[
 D_xS(y,x,\omega)\in
 K_{x,\lambda}(\omega):=\{q\in\mathbb R^n:H(x,q,\omega)\le\lambda\}
 \qquad\text{for almost every }y\in A_T.
\]
For a.e. such $x$, $K_{x,\lambda}(\omega)$ is closed and convex.
It therefore contains the average of these gradients. Hence
$H(x,Du_T(x,\omega),\omega)\le\lambda$ for almost every $x$.

Next we prove the averages have asymptotically stationary
increments.

Fix $h\in\mathbb R^n$. By \eqref{rand:covariance} and letting $y'=y-h$, we get
\[
 u_T(x+h,\omega)-u_T(h,\omega)
 =\frac{1}{|A_T|}\int_{A_T-h}
       \bigl(S(y',x,\tau_h\omega)-S(y',0,\tau_h\omega)\bigr)\,dy'.
\]
While
\[
u_T(x,\tau_h\omega)=\frac{1}{|A_T|}\int_{A_T}
       \bigl(S(y',x,\tau_h\omega)-S(y',0,\tau_h\omega)\bigr)\,dy'.
\]
It follows that
\[
 |u_T(x+h,\omega)-u_T(h,\omega)-u_T(x,\tau_h\omega)|
 \le L|x|\frac{|(A_T-h)\triangle A_T|}{|A_T|}.
\]

In the orthonormal coordinates determined by $e$ and the chosen
basis of $e^\perp$, the side lengths of $A_T$ are
$\ell_1=T$ and $\ell_i=2r_T$ for $2\le i\le n$.
If $h_i$ are the coordinates of $h$, then the overlap of the two
boxes has volume $\prod_{i=1}^n(\ell_i-|h_i|)_+$. Hence
\[
 \frac{|(A_T-h)\triangle A_T|}{|A_T|}
 =2\left[1-\prod_{i=1}^n
              \left(1-\frac{|h_i|}{\ell_i}\right)_+\right]
 \le 2\sum_{i=1}^n\frac{|h_i|}{\ell_i}.
\]
Therefore there is a constant $C(n,h)$ such that
\begin{equation}\label{eq:cylinder-stationarity-defect}
 |u_T(x+h,\omega)-u_T(h,\omega)-u_T(x,\tau_h\omega)|
 \le C(n,h)L|x|\bigl(T^{-1}+r_T^{-1}\bigr)\to 0, \text{ as }T\to \infty,
\end{equation}
where $r_T=\sqrt T$ and the convergence is uniform in a bounded domain.

We now apply Lemma~\ref{lem:random-convex-compactness} to $u_{T_j}$, $T_j=j+1$,
and get finite convex combinations $v_k$ of the tails of a subsequence,
with deterministic coefficients. They converge almost surely locally uniformly to a
normalized $L$-Lipschitz function $u$. The limit belongs to
$\mathcal S_\lambda(\omega)$ almost surely and has stationary
increments. The lemma also gives a vector 
$p_e\in\mathbb R^n$ independent of $\omega$ such that
$\mathbb E[u(x,\cdot)]=p_e\cdot x$ for every $x$.

Set
\[
\varphi_e(x,\omega)=u(x,\omega)-p_e\cdot x.
\]
Then $\varphi_e\in\mathcal{C}$ and $\HH(p_e)\le\lambda$. Thus
\[
p_e\in \mathcal K_\lambda\ne\varnothing.
\]

Finally, we identify $D_\lambda(e)=p_e\cdot e$.
Define $f(x):=\mathbb E[S(0,x,\cdot)]$. Lipschitz property \eqref{rand:endpoint-lip}
implies that $f$ is $L$-Lipschitz, and $f(0)=0$.
\[
 \mathbb E[S(y,x,\cdot)]
 =\mathbb E[S(0,x-y,\tau_y\cdot)]
 =f(x-y).
\]
Taking expectations in \eqref{eq:cylinder-average} at $x=e$ and
writing $y=-se+z$, we obtain
\[
 \begin{aligned}
 \mathbb E[u_T(e,\cdot)]
 &=\frac{1}{T|Q_T|}\int_{Q_T}\int_0^T
       \bigl(f((s+1)e-z)-f(se-z)\bigr)\,ds\,dz\\
 &=\frac{1}{T|Q_T|}\int_{Q_T}
       \left(\int_T^{T+1}f(se-z)\,ds
             -\int_0^1 f(se-z)\,ds\right)dz.
 \end{aligned}
\]
In the second line, the substitution $s'=s+1$ in the first
integral cancels the portion over $[1,T]$.

For $z\in Q_T$, we have $|z|\le\sqrt{n-1}\,r_T$.
If $s\in[T,T+1]$, then
\[
 |f(se-z)-f(Te)|
 \le L|se-z-Te|
 \le L(1+\sqrt{n-1}\,r_T).
\]
If $s\in[0,1]$, then $f(0)=0$ gives
\[
 |f(se-z)|\le L|se-z|\le L(1+\sqrt{n-1}\,r_T).
\]
So we can get
\begin{equation}\label{eq:cylinder-mean-error}
 \left|\mathbb E[u_T(e,\cdot)]-\frac{f(Te)}{T}\right|
 \le \frac{2L(1+\sqrt{n-1}\,r_T)}{T}
 \longrightarrow0 .
\end{equation}
By Theorem~\ref{rand:shape},
$T^{-1}S(0,Te,\omega)\to D_\lambda(e)$ almost surely.
Since $|S(0,Te,\omega)|/T\le L$, dominated convergence gives
\[
\frac{f(Te)}{T}
=\mathbb E\left[\frac{S(0,Te,\cdot)}{T}\right]\longrightarrow D_\lambda(e).
\]
By \eqref{eq:cylinder-mean-error}, we further have
\[
 \mathbb E[u_T(e,\cdot)]\longrightarrow D_\lambda(e).
\]

Since the coefficients are deterministic,
\[
\mathbb E[v_k(e,\cdot)]
=\sum_{\ell=k}^{N_k}\alpha_{k,\ell}\mathbb E[u_{T_{j_\ell}}(e,\cdot)]
\longrightarrow D_\lambda(e).
\]
Since $|v_k(e,\cdot)|\le L$, dominated convergence gives
\[
 p_e\cdot e=\mathbb E[u(e,\cdot)]
 =\lim_{k\to\infty}\mathbb E[v_k(e,\cdot)]=D_\lambda(e).
\]

This proves \textup{(ii)} and completes the proof.
\end{proof}

\begin{corollary}
\label{cor:critical-values}
We have $c(H)=\min_{p\in\R^n}\HH(p)=c_{\mathrm f}$.
\end{corollary}

\begin{proof}
Proposition~\ref{prop:polar-identification} at $\lambda=c_{\mathrm f}$ shows that $\mathcal K_{c_{\mathrm f}}\ne\varnothing$, so $c(H)\le c_{\mathrm f}$. Conversely, at $\lambda=c(H)$, an attained cell competitor $p_*\cdot x+\varphi_*(x,\omega)$ belongs to $\mathcal S_{c(H)}(\omega)$ almost surely, so $c_{\mathrm f}\le c(H)$ by Proposition~\ref{rand:free-critical}.
\end{proof}

\begin{proof}[Proof of Theorem~\ref{rand:main}]
	Proposition~\ref{rand:cell} gives the proof.
\end{proof}

\begin{proof}[Proof of Theorem~\ref{rand:main2}]
	Combine Theorem~\ref{rand:main}, Proposition~\ref{rand:free-critical}, Corollary~\ref{cor:critical-values}, Theorem~\ref{rand:all-levels}, and Proposition~\ref{prop:polar-identification}.
\end{proof}

\phantomsection

\end{document}